\documentclass[11pt,letterpaper]{amsart}
\usepackage[T1]{fontenc}
\usepackage{lmodern}
\usepackage{amsmath,amssymb,amsthm,amscd}
\usepackage{bbold}
\usepackage{mathrsfs}
\usepackage[margin=1in]{geometry}
\usepackage{microtype}
\usepackage{xcolor}
\usepackage{hyperref}
\hypersetup{colorlinks=true,linkcolor=blue,citecolor=blue,urlcolor=blue, pdftitle={Symmetric homology over arbitrary rings}}
\newif\ifrevision
\revisiontrue

\newtheorem{theorem}{Theorem}[section]
\newtheorem{proposition}[theorem]{Proposition}
\newtheorem{lemma}[theorem]{Lemma}
\newtheorem{corollary}[theorem]{Corollary}

\theoremstyle{definition}

\newtheorem{example}[theorem]{Example}
\theoremstyle{remark}
\newtheorem{remark}[theorem]{Remark}
\numberwithin{equation}{section}
\newcommand{\HS}{\mathrm{HS}}
\newcommand{\HSan}{\HS^{\mathrm{ani}}}%{\HS^{\boldsymbol{L}}}%
\newcommand{\HR}{\mathrm{HR}}
\newcommand{\TS}{T\Sigma}
\newcommand{\Tor}{\operatorname{Tor}}
\newcommand{\dS}{\Delta S}
\newcommand{\Mod}{\mathrm{Mod}}
\newcommand{\Ch}{\mathrm{Ch}}
\newcommand{\Alg}{\mathrm{Alg}}
\newcommand{\Bsym}{B_{\mathrm{sym}}}
\newcommand{\hocolim}{\operatorname{hocolim}}
\newcommand{\cC}{\mathcal C}
\newcommand{\cD}{\mathcal D}
\newcommand{\cF}{\mathcal F}
\newcommand{\cE}{\mathcal E}
\newcommand{\cM}{\mathcal M_k}
\newcommand{\Nv}{\mathcal N}
\newcommand{\DMod}{\mathcal D_{\mathrm{Mod}}}
\newcommand{\DTop}{\mathcal D_{\mathrm{Top}}}
\newcommand{\D}{D}
\newcommand{\E}{\mathbb E}
\newcommand{\bF}{\mathbb F}
\newcommand{\As}{\mathsf{As}}
\newcommand{\Com}{\mathsf{Com}}
\newcommand{\Sym}{\operatorname{Sym}}
\newcommand{\Linf}{\mathbb L_{E_\infty}}
\newcommand{\N}{\mathbb N}
\newcommand{\Z}{\mathbb Z}
\newcommand{\Q}{\mathbb Q}
\newcommand{\bL}{\boldsymbol{L}}

\newcommand{\Ani}{\operatorname{Ani}} % added

\title{Symmetric homology over arbitrary rings}
\author{Yuri Berest}
\address{Department of Mathematics,
Cornell University, Ithaca, NY 14853-4201, USA}
\email{berest@math.cornell.edu}
\author{Ajay C. Ramadoss}
\address{Department of Mathematics,
Indiana University,
Bloomington, IN 47405, USA}
\email{ajcramad@iu.edu}

\begin{document}
\begin{abstract}
We prove general structure theorems on symmetric homology of associative algebras over an arbitrary commutative ring $k$. First, we show that, for any $k$-algebra $A$, the symmetric homology $\HS_*(A)$ is naturally isomorphic to the homology of the two-sided bar construction $B(D,T,A)$, where $T$ is the tensor algebra monad and $D$ is the monad of the Barratt--Eccles operad.  This isomorphism respects the
$E_\infty$-structures and requires no flatness assumption on $A$.  If $A$
is flat over $k$, the bar construction $B(D,T,A)$ represents the derived
$E_\infty$-ification of $A$, i.e.\ the free $E_\infty$-algebra over $k$
generated by the associative algebra $A$.  Second, using an integral
Koszul resolution, we determine explicitly the symmetric homology of polynomial algebras
$k[x_1,\ldots,x_n]$ as $E_\infty$-algebras and construct a topological realization for
$\HS_*(k[x_1,\ldots,x_n])$ in terms of free infinite loop spaces.
These results settle two known conjectures on symmetric homology, going back to Fiedorowicz (1991) and  Ault-Fiedorowicz (2007).  The present paper was motivated by the beautiful recent work of Angelini-Knoll, Chan, Gerhardt, Merling and P\'eroux 
\cite{AKMP, ACGGM} on topological symmetric homology: we show how the classical (algebraic) symmetric homology is related
to the topological one through an intermediate theory, which we call the {\it animated symmetric homology}. 
%On ordinary algebras, 
%the relation between $\,\HS\,$, $\,\HSan\,$ and $\,T\Sigma\,$ is parallel to the relation between  $\,{\rm HH}\,$, $\,{\rm SH}\,$ and $\,{\rm THH}\,$,
%the classical Hochschild, Shukla and topological Hochschild homology, respectively.
\end{abstract}
\maketitle

\section{Introduction and main results}\label{sec:introduction}

This paper is a sequel to our earlier work \cite{BR23}, where we studied the structure of symmetric homology of associative algebras  over a field  of characteristic zero.  We showed that, for such algebras, there is a natural equivalence between symmetric homology and (one-dimensional) representation homology \cite{BKR}, and used this equivalence to verify two old conjectures on symmetric homology proposed by S. Ault and Z. Fiedorowicz  \cite{AF07}.  Unfortunately, the equivalence between symmetric and representation homology fails over general commutative rings: the methods of \cite{BR23} do not work in 
the integral case. The aim of the present paper is two-fold: first, we 
develop a new algebraic approach to symmetric homology and prove the Ault-Fiedorowicz conjectures in full generality over arbitrary commutative rings; second, we explain how these algebraic results are related to {\it topological} symmetric homology introduced and studied in the recent papers \cite{AKMP} and \cite{ACGGM}. 

We begin by  recalling  the classical definitions.
Symmetric homology can be viewed as a generalization of cyclic homology, where
symmetric groups take the place  of cyclic groups.  Recall that A. Connes 
\cite{Co} defined  cyclic homology using the cyclic category $\Delta C$ --- an extension of the simplicial category $\Delta$ by the family of cyclic groups $\{C_{n+1}\}_{n\geq0}$.  
This construction was formalized by Fiedorowicz and Loday \cite{FL}, who
introduced the general notion of a crossed simplicial group $\Delta G$.  
Apart from $\Delta$ and $\Delta C$, the most interesting example is the symmetric category $\dS$ associated to the family of symmetric groups
$\{\Sigma_{n+1}\}_{n\geq0}$.  In \cite{F}, Fiedorowicz showed that, for any
associative unital algebra $A$ over a commutative ring $k$, there is a
natural covariant functor
\[
  \Bsym A:\,\dS \longrightarrow \Mod_k\,,
  \qquad [n]\,\mapsto\, A^{\otimes(n+1)},
\]
called the \emph{symmetric bar construction}, which is parallel to the 
cyclic bar construction of \cite{Co}; by analogy with Connes'
definition of cyclic homology, he then defined the \emph{symmetric homology}
of $A$ by
\begin{equation}\label{eq:HS-definition}
  \HS_*(A):=\Tor_*^{\dS}(k,\Bsym A)\,.
\end{equation}
%
%where $k$ stands for the trivial right $\dS$-module.  
Despite similar definitions, symmetric homology is a more sophisticated homology theory than cyclic one. Over an arbitrary base ring, it turns out to be intrinsically related to stable homotopy theory. For example, 
if $ A = k[\Gamma] $ is the group algebra of a (discrete) group
$\Gamma $, there is a natural isomorphism:
\begin{equation}\label{eq:FThm}
\HS_*(k[\Gamma])\,\cong\,H_*(\Omega\,\Omega^\infty\Sigma^\infty(B\Gamma);k)\,,
\end{equation}
identifying the symmetric homology of $ k[\Gamma]$ with the Pontryagin algebra of the (based) loop space of the free infinite loop space generated by the classifying space of $\Gamma$.
An explanation of this phenomenon was proposed in the unpublished preprints
\cite{F} and \cite{AF07}, where a number of general results and conjectures on the structure of 
$\HS_*(A)$ for an arbitrary  $k$-algebra $A$ were stated.
Most of these results were proven later by Ault in his Ph.D. dissertation 
\cite{Au1} and the subsequent paper \cite{Au2}. In particular, 
the proof of the isomorphism \eqref{eq:FThm} (originally announced in \cite{F}) appears in \cite[Theorem 2]{Au1}, while in \cite{Au2}, it is shown that the symmetric homology of any algebra $ A$  can be represented by a canonical simplicial $k$-module $\HS(A)$ carrying the structure of an $E_\infty$-algebra over the Barratt--Eccles operad \cite{BE}. 
As a consequence, $\HS_*(A)=\pi_*[\HS(A)]$ is a graded commutative $k$-algebra equipped --- when $k=\mathbb F_p$ --- with Dyer--Lashof homology operations.
%\cite[Sections~3--4]{Au2}.
These observations are the starting point for the present paper. 

To state our results in a precise form we introduce more notation: we let 
$T$ denote the tensor algebra monad on $\Mod_k $ and $\D$ the monad associated to the Barratt--Eccles operad in the category of simplicial $k$-modules. Recall that the latter can be written explicitly as
\begin{equation}\label{eq:D-introduction}
 \D(V)=\bigoplus_{r\geq0}
 k[E_\bullet\Sigma_r]\otimes_{k[\Sigma_r]}V^{\otimes r},
\end{equation}
where $E_\bullet\Sigma_r$ is the nerve of the category with object set
$\Sigma_r$ and one map between any two objects.  The inclusion
of vertices $\Sigma_r\hookrightarrow E_\bullet\Sigma_r$ defines a morphism
of monads $T\to\D$.  Hence, for any $k$-algebra $A$, regarded as an
algebra over $T$, one can form the two-sided bar construction
$B_\bullet(\D,T,A)=\{\D(T^pA)\}_{p\geq0}$ (see, e.g.,
\cite[Section~9]{May}).  We denote by $B(\D,T,A)$  the chain complex
associated to this bisimplicial $k$-module (i.e.\ the normalized chain
complex of its diagonal). 
Our first result is

\begin{theorem}
\label{main:A}
Let $k$ be a commutative ring.  For any associative unital $k$-algebra $A$,
there is a natural isomorphism of graded commutative $k$-algebras
\begin{equation}
\label{eq:main-A}
 \HS_*(A)\cong H_*[B(\D,T,A)] \,.
\end{equation}
This isomorphism is induced by a natural zigzag of quasi-isomorphisms of
$E_\infty$-algebras $\HS(A)\simeq B(\D,T,A)$; in particular, for
$k=\mathbb F_p$, it is compatible with the Dyer--Lashof operations of \cite{Au2}.  
%Thus,Conjecture~\ref{conj:bar} holds true over an arbitrary commutative ring~$k$.
\end{theorem}
Theorem~\ref{main:A} provides a general formula for the symmetric homology of an
arbitrary $k$-algebra. It was originally announced in \cite{AF07} but its proof 
has (apparently) never been published. In fact, there has been a prevailing expectation among experts that the isomorphism \eqref{eq:main-A} fails for arbitrary algebras (see, e.g., \cite[Remark~3.3]{Au2}). The reason for this lies, perhaps, in how Theorem~\ref{main:A} was interpreted in \cite{AF07}: as  describing symmetric homology as ``the homology of the $E_\infty$-symmetrization of an algebra'', which is correct for $k$-flat algebras
(Theorem~\ref{main:B}) but false in general (Example~\ref{d:nonflat}).

 In \cite{BR23}, we  proved Theorem~\ref{main:A} (stated as Conjecture 2 in {\it loc.cit.}) for algebras $A$ over a field $k$ of characteristic $0$, using the equivalence of symmetric and representation homology. In the present paper, we give a direct proof for
arbitrary algebras, which is based on two observations.  First, for a tensor algebra $A=TV$, the $E_\infty$-algebra
$\HS(TV)$ can be described explicitly in terms of the undercategories of
the (augmented) symmetric category $\dS_+$, and it maps to $\D(V)$ by a
natural weak equivalence (see Lemmas~\ref{a:free-algebra}
and~\ref{a:aritywise-equivalence}).  In particular, for any $k$-module $V$,
we have
\begin{equation}
\label{eq:free-introduction}
 \HS_*(TV)\cong\bigoplus_{r\geq0}H_*(\Sigma_r,V^{\otimes r}).
\end{equation}
Second, the canonical resolution $B_\bullet(T,T,A)\to A$ of the algebra
$A$ by tensor algebras admits a $k$-linear contraction, which persists
after taking tensor powers.  This last fact explains why no additional
assumption on $A$ (e.g., no flatness over $k$) is needed.

\begin{example}
\label{rem:one-variable-introduction}
For the rank one module $V=k$, formula \eqref{eq:free-introduction} reads
$\,\HS_*(k[t])\cong\bigoplus_{r\geq0}H_*(\Sigma_r,k)\,$. In particular, we have
\[
 \HS_1(k[t])_{t^r}\,\cong\,H_1(\Sigma_r,k)\,\cong\, k \otimes_{\Z} \Sigma_r^{\rm ab} \,\cong\,
 \begin{cases}
  0,&r=0,1,\\
  k/2k,&r\geq2.
 \end{cases}
\]
which confirms \cite[Conjecture 94]{Au1} (see Corollary~\ref{a:one-variable}).
\end{example}

Next, we give a homotopy-theoretic interpretation of the bar construction
$B(\D,T,A)$.  Let $\cE$ denote the chain Barratt--Eccles operad, so that
$\cE$-algebras are $E_\infty$-algebras in the category of (non-negatively
graded) chain complexes over $k$.  There is a natural inclusion of operads
$\As\to\cE$, where $\As$ is the associative operad.  The restriction
functor along this inclusion has a left adjoint $R\mapsto\cE\circ_{\As}R$,
which is a left Quillen functor on the category of associative DG algebras.
We define the \emph{derived $E_\infty$-ification} of a $k$-algebra $A$ by
\begin{equation}\label{eq:Linf-introduction}
 \Linf(A):=\cE\circ_{\As}R,
\end{equation}
where $R\xrightarrow{\sim}A$ is a cofibrant DG algebra resolution of $A$.

\begin{theorem}
\label{main:B}
Let $A$ be an associative unital $k$-algebra that is {flat} as a $k$-module.
Then there is a natural isomorphism in the homotopy category of $E_\infty$-algebras over $k$:
\begin{equation}\label{eq:derived-introduction}
 B(\D,T,A)\cong\Linf(A)\,.
\end{equation}
Consequently,
there is a natural isomorphism of graded commutative algebras
\begin{equation}\label{eq:HS-Linf-introduction}
 \HS_*(A)\cong H_*[\Linf(A)].
\end{equation}
\end{theorem}
The isomorphism \eqref{eq:HS-Linf-introduction} should be viewed as a refinement of the key isomorphism of \cite{BR23}:
\begin{equation}
\label{eq:HS-HR-introduction}
\HS_*(A)\,\cong\,\HR_\ast(A,k)
\end{equation}
that identifies the symmetric homology of an algebra $A$ over a field $k$ of characteristic zero with its one-dimensional representation homology. Recall that, following \cite{BKR}, the latter is defined by $ \HR_*(A,k):=\pi_*[\bL(A)_{\mathrm{ab}}]$, where $\bL(\,\text{--}\,)_{\mathrm{ab}}$ is the (non-abelian) derived functor of the abelianization functor $A\mapsto A_{\mathrm{ab}}:=A/([A,A])$ on the category of simplicial associative algebras. Although both sides of \eqref{eq:HS-HR-introduction} make sense over an arbitrary $k$, this isomorphism is special to characteristic zero: it fails already for $A=k[t]$ when $k$ is not a $\Q$-algebra (see Example~\ref{rem:one-variable-introduction} and Theorem~\ref{main:D} below).

The flatness assumption in Theorem~\ref{main:B} is essential: for
example, for $k=\Z$ and $A=\mathbb F_2$, the symmetric homology
$\HS_*(\mathbb F_2)\cong\mathbb F_2$ is concentrated in degree $0$, while
$H_3[\Linf(\mathbb F_2)]\cong\mathbb F_2$ (see Example~\ref{d:nonflat}).
There is, however, a large class of algebras for which this assumption
holds automatically: it includes all monoid algebras $A=k[M]$ and, in
particular, the polynomial algebras over $k$.  In the last case the $E_\infty$-ification can be computed explicitly:
\begin{theorem}
\label{main:poly}
Let $V$ be a free module of rank $n$ over a commutative ring $k$, and let
$\Sym_k(V)$ be the symmetric algebra of $\,V$.
There is a $($noncanonical$)$ isomorphism in the homotopy category of $E_\infty$-algebras
over $k$:
\begin{equation}
\label{eq:poly-introduction}
 \Linf[\Sym_k(V)]\cong
 \E\Bigl(\,\bigoplus_{i=1}^n\wedge^iV[i-1]\Bigr) \ ,
\end{equation}
where $\E(W)$ denotes the free $\cE$-algebra generated by a graded $k$-module $W$.
Consequently, by Theorem~\ref{main:B}, there is an isomorphism of graded commutative algebras
\begin{equation}\label{eq:HS-poly-introduction}
 \HS_*[\Sym_k(V)]\cong
 H_*\Bigl[\E\Bigl(\,\bigoplus_{i=1}^n\wedge^iV[i-1]\Bigr)\Bigr].
\end{equation}
\end{theorem}

The reader may compare formula \eqref{eq:HS-poly-introduction} with
\cite[Theorem~1.2]{BR23}, which says that
\[
 \HS_*[\Sym_k(V)]\cong
 \mathbb{\Lambda}_k\Bigl(\,\bigoplus_{i=1}^n\wedge^iV[i-1]\Bigr)
\]
when $k$ is a field of characteristic zero.  In that case, the natural map
from the free $E_\infty$-algebra $\E(W)$ to the free graded commutative
algebra $\mathbb{\Lambda}_k(W)$ is a quasi-isomorphism, and \eqref{eq:HS-poly-introduction} reduces to the formula of \cite{BR23}. As in \cite{BR23}, the proof of Theorem~\ref{main:poly} is based on Koszul duality; however, a new ingredient is needed because the coinvariants of symmetric groups are not exact over an arbitrary ring. This ingredient is a square-free multigrading on the Koszul dual coalgebra 
of $\Sym_k(V)$, which allows us to split its cobar construction over $\Z$ (see
Theorem~\ref{k:squarefree-cobar}).

Similarly to \eqref{eq:free-introduction}, for an arbitrary graded module $W$
over a commutative ring $k$, we can write the homology of $\E(W)$ in the following form
\begin{equation}\label{Eqexpl}
H_n[\E(W)]\,\cong\, \bigoplus_{r \ge 0} \,\bigoplus_{p+q=n} H_p(\Sigma_r;\,(W^{\otimes r})_q)\ ,\quad \forall\,n \ge 0\,,
\end{equation}
where the group $ \Sigma_r $ acts on $ W^{\otimes r} $ by permutation of factors, with
$p$ and $q$ denoting the homological and internal grading, respectively. Thus, the isomorphism \eqref{eq:HS-poly-introduction} combined with \eqref{Eqexpl} for $\, W = \bigoplus_{i=1}^n\wedge^iV[i-1] $ gives an explicit `algebraic' formula, expressing the symmetric homology $\HS_*[\Sym_k(V)]$ in terms of the homology of the 
symmetric groups $\Sigma_r $ (with twisted coefficients).

\vspace{1ex}

The isomorphism \eqref{eq:HS-poly-introduction} can also be recast in a topological form:
\begin{corollary}[{\cite[Conjecture~1]{AF07}}]
\label{main:corollary}
Let $k$ be an arbitrary commutative ring.
For any $n\geq1$, there is an isomorphism of graded algebras
\begin{equation}
\label{eq:AF-polynomial}
 \HS_*(k[x_1,\ldots,x_n])\cong
 H_*\!\left(
 \prod_{i=1}^n C_\infty(S^0)\times
 \prod_{i=2}^n\Omega^\infty\Sigma^\infty(S^{i-1})^{\binom ni};\,k
 \right),
\end{equation}
where $\Omega^\infty\Sigma^\infty$ is the stable homotopy functor and
$C_\infty$ is the monad associated to the little $\infty$-cubes operad,
both defined as functors on the category of based spaces. The algebra structure on the right-hand side of \eqref{eq:AF-polynomial} is given by the Pontryagin product.
\end{corollary}
Formula \eqref{eq:AF-polynomial}  was originally proposed as a conjecture in \cite{AF07}. For an arbitrary ring $k$, it seems to have been proven only for $n=1$, in which case the polynomial ring is the free monoid algebra on one generator, and the result follows from a theorem of Fiedorowicz \cite{F} (proved as Theorem 38 in \cite{Au1}). In \cite{BR23}, we verified  \eqref{eq:AF-polynomial} for an arbitrary $n \ge 1 $ but under the assumption that $k$ is a field of characteristic zero.
We remark that, in general, the isomorphism \eqref{eq:AF-polynomial} 
%follows  from
%\eqref{eq:HS-poly-introduction} and the well-known fact that the free
%$\cE$-algebra $\E(k[d])$ on one generator of degree $d$ is a chain model
%for the free $E_\infty$-space $C_\infty(S^d)$; it 
is induced by a zigzag of quasi-isomorphisms of $E_\infty$-algebras (see Section~\ref{sec:topological}); hence, for $k=\mathbb F_p$, it is compatible with the Dyer--Lashof operations of \cite{Au2}.
In Section~\ref{sec:localization}, we also show that the symmetric
homology of flat algebras commutes with central localization
(Proposition~\ref{prop:localization}) and relate \eqref{eq:AF-polynomial}
to the known formula for Laurent polynomials
(Corollary~\ref{cor:group_completion}).

\vspace{2ex}

The present paper was motivated by the very interesting recent work of
Angelini-Knoll, Merling and P\'eroux \cite{AKMP} and Angelini-Knoll, Chan,
Gerhardt, Merling and P\'eroux \cite{ACGGM}.  In \cite{AKMP}, the authors
construct topological analogues of the homology theories associated to
arbitrary crossed simplicial groups.  In particular, for an $E_1$-ring
spectrum $R$, they define its \emph{topological symmetric homology}
$\TS(R)$ as the homotopy colimit of a homotopy coherent version of the
symmetric bar construction:
\begin{equation}\label{eq:TS-introduction}
 \TS(R):=\hocolim_{[n]\in\dS}\,R^{\wedge(n+1)}.
\end{equation}
The main result of \cite{ACGGM} says that $\TS(R)$ carries a canonical
structure of an $E_\infty$-ring spectrum and, as such, it is the
\emph{free} $E_\infty$-ring spectrum generated by $R$: there is a natural
equivalence
\begin{equation}\label{eq:ACGMP-introduction}
 \TS(R)\simeq f_!R,
\end{equation}
where $f_!$ is the left adjoint of the forgetful functor from
$E_\infty$-ring spectra to $E_1$-ring spectra (see
\cite[Theorem~2.2.5 and Corollary~3.2.3]{ACGGM}).  As pointed out in
\cite{ACGGM}, the equivalence \eqref{eq:ACGMP-introduction} can be viewed
as a topological refinement of the isomorphism
\eqref{eq:HS-HR-introduction}, in which the free $E_\infty$-ring spectrum
plays the role of derived abelianization and --- notably --- no assumption
on characteristic is needed.  This raises a natural question: 
can one deduce algebraic results about symmetric homology (such as Theorem~\ref{main:A} and Theorem~\ref{main:B}) from the topological ones in \cite{AKMP} and \cite{ACGGM}? More generally, what is the relation between algebraic and topological symmetric homology?

The answer is not as immediate as one might expect.  
On the one hand, \eqref{eq:ACGMP-introduction} tells us what the correct replacement for
\eqref{eq:HS-HR-introduction} should be: over an arbitrary ring $k$, the
derived abelianization of $A$ has to be replaced by its derived
$E_\infty$-ification, in agreement with Theorem~\ref{main:B}.  On the
other hand, topological symmetric homology is intrinsically derived: it is
defined in terms of derived tensor (smash) powers of $A$, while the
symmetric bar construction defining $\HS_*(A)$ --- as well as the
two-sided bar construction of Theorem~\ref{main:A} --- is defined in terms
of ordinary tensor powers.  These agree when $A$ is flat over $k$ but not
in general.  Thus, the topological theory cannot be used directly to study
$\HS_*(A)$ for arbitrary $k$-algebras.
To clarify the relation between algebraic and topological symmetric homology
we introduce an intermediate theory which is related to both in a natural way. We call this theory the \emph{animated symmetric homology}, borrowing the terminology from \cite{CS24}.

Recall that a category $\cC$ is \emph{algebraic} if there is a
small full subcategory $\mathcal F_{\mathcal C}\subset\mathcal C$, closed
under finite coproducts, such that the restricted Yoneda functor gives an
equivalence
\begin{equation}\label{eq:algebraic-category}
 \mathcal C\,\simeq\,
 \operatorname{Fun}_{\Pi}(\mathcal F_{\mathcal C}^{\mathrm{op}},\mathrm{Set})\,,
\end{equation}
where $\operatorname{Fun}_{\Pi}$ denotes the category of functors
preserving finite products.  
%The objects of $\mathcal F_{\mathcal C}$ are compact projective in $\mathcal C$.  
For example, the categories
$\mathrm{Set}$, $\Mod_k$ and $\Alg_k$ are algebraic, with
$\mathcal F_{\mathcal C}$ consisting of finite sets, finitely generated
free $k$-modules and finitely generated free $k$-algebras, respectively.
For an algebraic category $\mathcal C$, K. \v{C}esnavi\v{c}ius and P. Scholze \cite{CS24} define an $\infty$-category $\Ani(\mathcal C)$ --- called the
\emph{animation} of $\mathcal C$ --- by replacing in
\eqref{eq:algebraic-category} the category of sets with the
$\infty$-category ${\mathcal S}$ of spaces (called {\it anima} in \cite{CS24}):
\begin{equation}\label{eq:animation-introduction}
 \Ani(\mathcal C):=
 \operatorname{Fun}_{\Pi}(\mathcal F_{\mathcal C}^{\mathrm{op}},{\mathcal S})\,.
\end{equation}
where $\operatorname{Fun}_{\Pi}$ denotes now the $\infty$-category of product-preserving $\infty$-functors ${\mathcal N}\mathcal F_{\mathcal C}^{\mathrm{op}} \to {\mathcal S}$. 
Equivalently, $\Ani(\mathcal C)$ is obtained from
$\mathcal F_{\mathcal C}$ by freely adjoining all sifted ($\infty$-categorical) colimits, i.e.\
replacing the reflexive coequalizers ($\Delta_{\le 1}^{\rm op}$-indexed
colimits) in $\mathcal C$ with geometric realizations
($\Delta^{\rm op}$-indexed colimits).  In classical terms,
$\Ani(\mathcal C)$ is the $\infty$-category obtained from the category of
simplicial objects in $\mathcal C$ by inverting weak equivalences: thus,
animation is a modern incarnation of Quillen's `non-abelian derived
category' ({\it cf.} \cite[Section 5.8.8]{HTT}).  The category $\mathcal C$ embeds in $\Ani(\mathcal C)$ as the
full subcategory of discrete objects, and this embedding has a left
adjoint $\pi_0$.

If the category ${\it \mathcal C} $ is additive, the $\infty$-category of spaces
in \eqref{eq:animation-introduction} can be replaced by the $\infty$-category $ \mathrm{Sp}_{\geq0} $  of connective spectra, and the natural inclusion 
$\mathrm{Sp}_{\geq0}\hookrightarrow\mathrm{Sp}$ induces a fully faithful functor
\begin{equation}\label{eq:derived-category-introduction}
 \Ani(\mathcal C)\,\simeq\,
 \operatorname{Fun}_{\Pi}(\mathcal F_{\mathcal C}^{\mathrm{op}},\mathrm{Sp}_{\geq0})
 \,\hookrightarrow\,
 \operatorname{Fun}_{\Pi}(\mathcal F_{\mathcal C}^{\mathrm{op}},\mathrm{Sp})
 =: D(\mathcal C)\,,
\end{equation}
where $D(\mathcal C)$ is a stable $\infty$-category called the {\it 
derived $\infty$-category} of ${\mathcal C}$.
For
$\mathcal C=\Mod_k$, \eqref{eq:derived-category-introduction} is the
inclusion $D(k)_{\geq0}\hookrightarrow D(k)$ of connective complexes into
the (unbounded) derived $\infty$-category of $k$, while for $\mathcal C=\Alg_k$, we
get the $\infty$-category of \emph{animated} associative $k$-algebras 
$$
\mathrm{AAlg}_k:=\Ani(\Alg_k)\simeq s\Alg_k[W^{-1}]
\,,
$$
which can be identified with the $\infty$-category of $E_1$-algebras in $D(k)_{\geq0}$.

Any functor $F:\mathcal C\to\mathcal D$ between
algebraic categories that preserves filtered colimits and reflexive
coequalizers extends uniquely to a functor
$\Ani(F):\Ani(\mathcal C)\to\Ani(\mathcal D)$ that preserves sifted
colimits and agrees with $F$ on $\mathcal F_{\mathcal C}$.  The functor
$\Ani(F)$, called in \cite{CS24} the \emph{animation} of $F$, plays the
role of the (non-abelian) left derived functor of $F$: we will therefore also use the notation $\,\bL F:=\Ani(F)\,$.
For example, $\otimes_k^{\bL}$ and
$\bL(\,\text{--}\,)_{\mathrm{ab}}$ are the animations of the tensor
product of $k$-modules and of the abelianization functor of $k$-algebras,
respectively.  Just as in the case of classical derived functors,
animation does not respect composition:  there is only a
natural transformation
\begin{equation}\label{eq:animation-composition}
 \bL G\circ\bL F\,\to\,\bL(G\circ F)\,,
\end{equation}
which need not be an equivalence in general (see \cite[Proposition~5.1.5]{CS24}).

We apply the above categorical formalism to the symmetric bar
construction, which we regard as a functor
\begin{equation}\label{eq:Bsym-functor}
 \Bsym:\Alg_k\,\to\,\operatorname{Fun}(\dS,\Mod_k)\,,
 \qquad A\mapsto\Bsym A\,.
\end{equation}
Our starting observation is that the category
$\operatorname{Fun}(\dS,\Mod_k)$ of $\dS$-modules is algebraic (and
additive), and its animation is the $\infty$-category
$\operatorname{Fun}(\dS,D(k)_{\geq0})$ of homotopy coherent
$\dS$-diagrams in $D(k)_{\geq0}$ (see Lemma~\ref{an:diagram-animation}).
Since the functor \eqref{eq:Bsym-functor} preserves filtered colimits and
reflexive coequalizers, it admits an animation
\begin{equation}
\label{eq:AniBsym}
 \bL\Bsym:=\Ani(\Bsym):\ \mathrm{AAlg}_k\,\to\,
 \operatorname{Fun}(\dS,D(k)_{\geq0})\,,
\end{equation}
which we call the \emph{animated symmetric bar construction}
({\it cf.} the construction of the cotangent complex in
\cite[5.1.8]{CS24}).  In Section~\ref{sec:animated}, we show (see
Proposition~\ref{an:animated-bar}) that, for any $ A\in\mathrm{AAlg}_k$,
the functor $\bL\Bsym(A)$ is given by
\begin{equation}\label{eq:AniBsym-explicit}
 [n]\,\mapsto\, A^{\otimes_k^{\bL}(n+1)}\,,
\end{equation}
where $A$ is regarded as an $E_1$-algebra in $D(k)_{\geq0}$.  Thus, the
animation of the classical symmetric bar construction is precisely its
`derived' (homotopy coherent) version that appears in the definition
\eqref{eq:TS-introduction} of topological symmetric homology, with the
sphere spectrum replaced by the Eilenberg--Mac~Lane spectrum $Hk$.

We now define the \emph{animated symmetric homology}
of an algebra $A\in\mathrm{AAlg}_k$ by
\begin{equation}\label{eq:animated-introduction-definition}
 \HSan(A):=\hocolim_{\dS}\,[\bL\Bsym(A)]\,,
 \qquad
 \HSan_*(A):= \pi_*[\HSan(A)]\,.
\end{equation}
Note that $\hocolim_{\dS}$ is the animation of the functor
$\operatorname{colim}_{\dS}:\operatorname{Fun}(\dS,\Mod_k)\to\Mod_k$,
i.e.\ its (total) left derived functor, whose homotopy groups can be identified with the classical $\Tor_*^{\dS}(k,\,\text{--}\,)$ via the Dold-Kan correspondence.  Thus, \eqref{eq:animated-introduction-definition} can be written in the form
\begin{equation}
\label{eq:HSan-composition}
 \HSan\,=\,\bL\operatorname{colim}_{\dS}\circ\,\bL\Bsym\,,
\end{equation}
while the classical definition \eqref{eq:HS-definition}  for an
ordinary algebra $A$ reads $\HS_*(A)\cong H_*[\bL\operatorname{colim}_{\dS}(\Bsym A)]$.  In other words, in the definition of classical symmetric homology, only the colimit functor is derived, while in
\eqref{eq:animated-introduction-definition}, both the colimit and the
symmetric bar construction are. 

Next, we explain the relation of the animated symmetric homology to the
topological one.  Let $K$ be a commutative ring
spectrum.  For an $E_1$-algebra $R$ in the category $\Mod_K$ of $K$-module
spectra, the \emph{relative} topological symmetric homology $\TS(R/K)$ is
defined by formula \eqref{eq:TS-introduction}, with smash products taken
over $K$ (see \cite[Definition~5.1.2]{ACGGM}).  Now, let $K=Hk$.  The symmetric monoidal equivalence $\Mod_{Hk}\simeq D(k)$ identifies connective $E_1$-algebras in $\Mod_{Hk}$ with animated associative $k$-algebras, and it follows from
\eqref{eq:AniBsym-explicit} that
\begin{equation}
\label{eq:HSan-TS}
 \HSan(A)\,\simeq\,\TS(HA/Hk)\,,
\end{equation}
where $HA$ denotes the $Hk$-algebra corresponding to
$A\in\mathrm{AAlg}_k$.  Thus, the animated symmetric homology of $A$ is the topological symmetric homology of a (connective) ring spectrum over $Hk$; in particular, $\HSan(A)$ carries a natural structure of an $E_\infty$-algebra in $D(k)_{\ge 0}$. From \cite{ACGGM}, we conclude
\begin{proposition}[{{\it cf.}\ \cite{ACGGM}}]\label{main:C0}
%For any $A\in\mathrm{AAlg}_k$, 
There are natural equivalences
of $E_\infty$-algebras in $D(k)_{\geq0}:$
\begin{equation}
\label{eq:animated-introduction}
 \HSan(A)\,\simeq\,\Linf(A)\,\simeq\, B^{\bL}(\D,T,A)\,,
\end{equation}
where $\Linf$ is the left adjoint of the forgetful functor from
$E_\infty$-algebras to $E_1$-algebras in $D(k)_{\geq0}$ and
$B^{\bL}(\D,T,A)$ is the derived bar construction
$($defined in terms of derived tensor products over $k$$)$.
\end{proposition}
The first equivalence in \eqref{eq:animated-introduction} is a consequence of \eqref{eq:HSan-TS} and \cite[Theorem~3.2.1]{ACGGM} applied in the symmetric monoidal $\infty$-category $ \operatorname{Mod}_{Hk}$. The second follows from the monadic resolution, in line with the free-resolution argument suggested in \cite[Remark 3.2.4]{ACGGM}.

Formula \eqref{eq:HSan-TS} expresses the functor $ \HSan $ in terms of $ \TS $. Conversely, and perhaps more surprisingly, $\TS $ can be also recovered from $\HSan$  on animated $k$-algebras:
\begin{equation}
\label{an:Q-models}
 \TS(HA)\,\simeq\,A\otimes_{\mathcal Q}^{\bL}\HSan(\mathcal Q)\,,
\end{equation}
where $\mathcal Q =\mathcal Q_k^{\mathrm{ani}}(A)$ is the {\it animation} of Mac Lane's classical ${\mathcal Q}$-construction whose definition \eqref{an:Q-functor} is parallel to that of \eqref{eq:Bsym-functor}. We note that this animated 
${\mathcal Q}$-construction agrees with the topological one  defined by G. Horel and M. Ramzi in \cite{HR21} (see Propositions~\ref{an:animated-Q} and~\ref{an:maclane-comparison}).

Our main observation is
that the animated symmetric homology is completely determined by the
classical one, although the two theories do {\it not} agree in general: for an
ordinary algebra $A$, the canonical map of $\dS$-diagrams
$\bL\Bsym(A)\to\Bsym(A)$, given by the natural maps $A^{\otimes_k^{\bL}(n+1)}\to A^{\otimes(n+1)}$, is an equivalence only when $A$ is flat over $k$. The next theorem makes the relation between the classical and animated symmetric homology precise.

\begin{theorem}\label{main:C}
Let $k$ be a commutative ring.
\begin{enumerate}
\item[$(a)$] The functor $\HSan$ is the unique functor from
$\mathrm{AAlg}_k$ to $E_\infty$-algebras in $D(k)_{\geq0}$ that preserves
sifted colimits and agrees, on finitely generated free algebras, with
Ault's functor $A\mapsto\HS(A)$.
\item[$(b)$] For any ordinary $k$-algebra $A$, there is a natural map of
$E_\infty$-algebras $\HSan(A)\to\HS(A)$ that fits into the commutative
diagram
\begin{equation}\label{eq:square-introduction}
\begin{CD}
 \HSan(A) @>{\ \sim\ }>> B^{\bL}(\D,T,A)\\
 @VVV @VVV\\
 \HS(A) @>{\ \sim\ }>> B(\D,T,A)
\end{CD}
\end{equation}
where the top arrow is \eqref{eq:animated-introduction}, the bottom arrow
is the equivalence of Theorem~\ref{main:A}, and the right vertical arrow is
induced by the natural maps from derived to ordinary tensor powers.  If
$A$ is flat over $k$, all arrows in \eqref{eq:square-introduction} are
equivalences; in particular, there is a natural isomorphism of graded
commutative algebras $\HSan_*(A)\cong\HS_*(A)$, which is compatible with
Dyer--Lashof operations when $k=\mathbb F_p$.
\end{enumerate}
\end{theorem}
Note that Theorem~\ref{main:B} is a formal consequence of
Theorem~\ref{main:A}, Proposition~\ref{main:C0} and Theorem~\ref{main:C}
(we will give, however, a direct proof of this result that is independent
of \cite{ACGGM}).  On the other hand, the results of \cite{ACGGM} do not
by themselves identify the underived bar construction $B(\D,T,A)$ for
non-flat algebras, nor do they give the formula \eqref{eq:AF-polynomial}:
these are provided by Theorem~\ref{main:A} and Theorem~\ref{main:poly},
respectively.  For non-flat algebras, the vertical arrows in
\eqref{eq:square-introduction} are not equivalences in general: e.g.,
$\HSan_3(\mathbb F_2)\cong\mathbb F_2$, while $\HS_3(\mathbb F_2)=0$ (for
$k=\Z$).  Thus, for an arbitrary $k$-algebra $A$, there are
three different symmetric homology theories, related by natural maps of
$E_\infty$-algebras
\begin{equation}
\label{eq:topological-introduction-comparison}
 \TS(HA)\,\rightarrow\, \HSan(A)\,\rightarrow\,\HS(A)\,.
\end{equation}
Here, all complexes of $k$-modules are transported to $Hk$-module spectra. The first map in \eqref{eq:topological-introduction-comparison} is the composition of
the canonical map $ \TS(HA) \to \TS(HA/Hk)$, changing the base from the sphere spectrum to $Hk$ (see \cite[Remark~5.2.2]{ACGGM}), with the equivalence \eqref{eq:HSan-TS}; the second map replaces derived tensor powers over $k$ by ordinary ones.  
%The results of \cite{ACGGM} identify the first two terms of \eqref{eq:topological-introduction-comparison} with free $E_\infty$-algebras, while Theorem~\ref{main:A} identifies the last one with the (underived) bar construction $B(\D,T,A)$.

The above relation between $\HS$, $\HSan$ and $\TS$ is analogous to the relation
between the classical Hochschild homology $\mathrm{HH}$, the Shukla
homology $\mathrm{SH}$ and the topological Hochschild homology
$\mathrm{THH}$, respectively. Indeed, the Shukla homology is defined by deriving the Hochschild complex with respect to free simplicial resolutions, and it agrees with the Hochschild homology for algebras that are flat over $k$ \cite{Sh}. On the other hand, by a
well-known theorem of Pirashvili and Waldhausen \cite{PW}, the topological
Hochschild homology of $HA$ is isomorphic to the Mac~Lane homology of $A$,
which maps naturally to the Shukla homology of $A$ over $\Z$, and hence to
the Shukla and Hochschild homology of $A$ over $k$ (see \cite{BP}).
Thus, for any $k$-algebra $A$, we have canonical maps
\begin{equation}\label{eq:THH}
 \mathrm{THH}_*(HA)\,\to\,\mathrm{SH}_*(A/k)\,\to\,\mathrm{HH}_*(A/k)\,,
\end{equation}
which should be compared with \eqref{eq:topological-introduction-comparison}.
In Section~\ref{sec:topological-homology-comparison}, we make this analogy
precise in terms of the animation of Mac~Lane's cubical construction, using a recent result
of Horel and Ramzi \cite{HR21} (see Proposition~\ref{an:maclane-comparison}).

%
%of associative algebras (see \cite{BP}): there are natural maps
%$$
%\mathrm{HML}_*(A)\to\mathrm{SH}_*(A/\Z)\to\mathrm{SH}_*(A/k)\to
%\mathrm{HH}_*(A/k)\,,
%$$
%where the Shukla homology $\mathrm{SH}_*$ \cite{Sh} is the derived version
%of the Hochschild homology $\mathrm{HH}_*$, agreeing with it for flat
%algebras, and the Mac~Lane homology $\mathrm{HML}_*$ is isomorphic to the
%topological Hochschild homology of $HA$ \cite{PW}.  (Since
%$\mathrm{HML}_*$ is defined over $\Z$, the precise analogue of the first
%of these maps is the map from $\TS(HA)$ to the animated symmetric homology
%of $A$ over $\Z$.)}
% 

Finally, we clarify the relation between symmetric homology and
representation homology over an arbitrary ring.  By definition, the derived
abelianization $\bL(A)_{\mathrm{ab}}$ is the free simplicial commutative
$k$-algebra generated by $A$ (in the homotopy invariant sense).  Since (the normalization of) a simplicial
commutative algebra is an $E_\infty$-algebra, there is a natural map of
$E_\infty$-algebras
\begin{equation}
\label{eq:comparison-introduction}
 \Linf(A)\longrightarrow\bL(A)_{\mathrm{ab}}.
\end{equation}
For flat algebras, this map induces on homology the natural map
$\HS_*(A)\to\HR_*(A,k)$ constructed in \cite[Proposition~3.1]{BR23} (see
Proposition~\ref{prop:comparison-to-representation}).
\begin{theorem}\label{main:D}
The map \eqref{eq:comparison-introduction} is an equivalence for all
$A\in\mathrm{AAlg}_k$ if and only if $k$ is a $\Q$-algebra.  Consequently,
if $k$ is a $\Q$-algebra, there is a natural isomorphism
$\HS_*(A)\cong\HR_*(A,k)$ for any $k$-algebra $A$ that is flat over $k$.
\end{theorem}
Theorem~\ref{main:D} extends the main theorem of \cite{BR23} from
fields of characteristic zero to flat algebras over arbitrary commutative
$\Q$-algebras. As was already pointed out in \cite{BR23} (see {\it loc. cit.}, Remark 1.1), if $k$ is not a $\Q$-algebra, the  map $\HS_*(A)\to\HR_*(A,k)$ is not an isomorphism for $A=k[t]$. Hence, the above result is the best possible.

In terms of animation, the relation between $\HS$, $\HSan$ and $\HR$
can be summarized as follows.  Consider the functors
$\Bsym:\Alg_k\to\operatorname{Fun}(\dS,\Mod_k)$ and
$\operatorname{colim}_{\dS}:\operatorname{Fun}(\dS,\Mod_k)\to\Mod_k$.
Their composition is the abelianization functor
$A\mapsto\HS_0(A)\cong A_{\mathrm{ab}}$ (see \cite[Theorem~86]{Au1}),
whose animation is $\bL(A)_{\mathrm{ab}}$.
Hence, for an ordinary $k$-algebra $A$, we have natural isomorphisms
\begin{equation}\label{eq:three-theories}
\begin{aligned}
 \HS_*(A)&\cong H_*[\bL\operatorname{colim}_{\dS}(\Bsym A)]\,,\\*[1ex]
 \HSan_*(A)&\cong
 H_*[(\bL\operatorname{colim}_{\dS}\circ\,\bL\Bsym)(A)]\,,\\*[1ex]
 \HR_*(A,k)&\cong H_*[\bL(\operatorname{colim}_{\dS}\circ\Bsym)(A)]\,,
\end{aligned}
\end{equation}
which show that the three theories are obtained from the same pair of functors: by
deriving only the colimit, by deriving both functors separately, and by
deriving their composition.  Moreover, on underlying
complexes, the map \eqref{eq:comparison-introduction} is nothing but the
natural transformation \eqref{eq:animation-composition} for $F=\Bsym$ and
$G=\operatorname{colim}_{\dS}$ (see Remark~\ref{an:animation-and-HR}).
Theorem~\ref{main:D} can therefore be
restated by saying that animation commutes with the composition of the
functors $\Bsym$ and $\operatorname{colim}_{\dS}$ if and only if $k$ is a
$\Q$-algebra.  By \cite[Proposition~5.1.5]{CS24}, a sufficient condition
for this is that the complex $\bL\operatorname{colim}_{\dS}(\Bsym F)$ be
discrete for every finitely generated free algebra $F$, i.e.\
$\Tor_i^{\dS}(k,\Bsym F)=0$ for all $i>0$.  For fields of characteristic
zero, this is precisely the key vanishing result of \cite{BR23} (see
\emph{loc.~cit.}, Proposition~3.2), while for rings $k$ that are not
$\Q$-algebras, it fails already for $F=k[t]$
(cf.~Example~\ref{rem:one-variable-introduction}).

The paper is organized as follows.  Sections~\ref{a:section}, \ref{sec:derived} and \ref{sec:koszul}
contain the proofs of Theorems~\ref{main:A}, \ref{main:B} and
\ref{main:poly}, respectively; in Section~\ref{sec:derived}, we also work out an example of a non-flat algebra for which the isomorphism
\eqref{eq:HS-Linf-introduction} fails.
Section~\ref{sec:topological} relates free
$E_\infty$-algebras to free $E_\infty$-spaces and contains the proof of
Corollary~\ref{main:corollary}, as well as the localization results.  In
Section~\ref{sec:animated}, after a brief overview of the animation formalism of \cite{CS24}, we
introduce the animated symmetric homology and prove
Proposition~\ref{main:C0} and part $(a)$ of Theorem~\ref{main:C}.
Finally, in Section~\ref{sec:comparisons}, we prove part $(b)$ of
Theorem~\ref{main:C} and Theorem~\ref{main:D}, and compare the animated
symmetric homology with the topological symmetric and Hochschild
homology.

\subsection*{Notation and conventions}
Throughout the paper, $k$ denotes a commutative ground ring.  An algebra
means an associative $k$-algebra with $1$.  An unadorned tensor product
$\otimes$ stands for the tensor product over $k$.  Chain complexes are
non-negatively graded, with differential of degree $-1$; $k[d]$ denotes
the module $k$ placed in degree $d$, and $W[d]:=W\otimes k[d]$.  We write
$N$ for the Dold--Kan normalization functor, $\Nv$ for the nerve of a
category, and $C_\bullet(X;k)$ for the normalized chains on a simplicial
set $X$.  A weak equivalence of simplicial modules means a
quasi-isomorphism after normalization, and the symbol $\simeq$ allows a
zigzag of weak equivalences.  For a graded $k$-module $W$, $\Sym(W)$
denotes the free graded commutative algebra generated by $W$, with Koszul
signs; when $k$ is a field of characteristic zero, this is the graded
symmetric algebra $\Lambda_k(W)$ of \cite{BR23}.  We write
$[a,b]=ab-(-1)^{|a||b|}ba$ for the graded commutator.  A free
$\cE$-algebra $\E(W)$ on a graded module $W$ with zero differential still
carries the differential coming from the operad $\cE$.  All operadic
constructions include arity $0$, with the convention $V^{\otimes0}=k$.

\section{Symmetric homology and the two-sided bar construction}
\label{a:section}

In this section, we prove Theorem~\ref{main:A}.  Throughout, $k$ is a
commutative ring and $A$ is an associative unital $k$-algebra; no flatness
assumption is imposed.  We work with simplicial $k$-modules, and tensor
products of simplicial modules are taken degreewise.

\subsection{Ordered fibers and two compatible actions}

Write $\underline r=\{1,\ldots,r\}$, with $\underline0=\varnothing$.  We
use the description of the augmented symmetric category $\dS_+$ as the
category of noncommutative sets (see \cite[Section~1.1]{Au1}): its objects
are the sets $\underline r$, $r\geq0$, and a morphism
$f:\underline r\to\underline s$ is a set map together with a linear order
on each fiber.  For a composite $gf$, the fiber over $j\in\underline t$ is
ordered by concatenating the ordered fibers $f^{-1}(i)$ in the prescribed
order of $i\in g^{-1}(j)$.  The object $\underline0$ is initial, and
$\underline r$ corresponds to $[r-1]$ under the usual indexing.  Ordered
disjoint union makes $\dS_+$ a permutative category
\cite[Proposition~9]{Au1}.

Let $\As(r)$ be the discrete category of linear orders on $\underline r$.
These categories form the unital associative operad: substitution replaces
each letter of an ordered word by another ordered word.  Let $\cD(r)$ be
the chaotic category on the same set of orders: there is exactly one arrow
between any two objects.  The same substitution defines an operad $\cD$,
and the inclusion of discrete categories gives a map $\As\to\cD$.  This is
the categorical Barratt--Eccles operad; its nerve is
$\Nv\cD(r)=E_\bullet\Sigma_r$.

Put
\[
 \cF(r):=\underline r\backslash\dS_+.
\]
An object of $\cF(r)$ is a morphism $f:\underline r\to\underline s$, and an
arrow from $f$ to $f'$ is a morphism $u:\underline s\to\underline s'$ with
$uf=f'$.  Relabeling of inputs gives a right action of $\Sigma_r$ on
$\cF(r)$.  Define a functor
\[
 \pi_r:\cF(r)\longrightarrow\cD(r)
\]
by reading the ordered fibers of $f$ over $1,\ldots,s$, in that order: the
resulting word contains each element of $\underline r$ exactly once.  On
arrows there is a unique possible definition, since $\cD(r)$ is chaotic.
The collection $\cF=\{\cF(r)\}_{r\geq0}$ carries two actions.

\smallskip
\noindent\emph{The right action of $\As$.}
Given $f:\underline r\to\underline s$ in $\cF(r)$ and orders
$a_i\in\As(k_i)$, $1\leq i\leq r$, let $K=\sum_ik_i$, regard
$\underline K$ as the disjoint union of consecutive blocks of sizes
$k_1,\ldots,k_r$, and let $g_{\boldsymbol a}:\underline K\to\underline r$
be the morphism in $\dS_+$ that sends the $i$th block to $i$, with fiber
ordered by $a_i$.  Put
\[
 f\cdot(a_1,\ldots,a_r):=f g_{\boldsymbol a}\ \in\ \cF(K).
\]
An arrow $u:f\to f'$ is sent to the same arrow $u$ between the composites.

\smallskip
\noindent\emph{The left action of $\cD$.}
Given an order $\sigma=(i_1,\ldots,i_t)\in\cD(t)$ and objects
$f_i:\underline{r_i}\to\underline{s_i}$ of $\cF(r_i)$, form the disjoint
union $f_1\sqcup\cdots\sqcup f_t$, using consecutive input and output
blocks, and then reorder the output blocks in the order $i_1,\ldots,i_t$.
We denote the resulting object of $\cF(\sum_ir_i)$ by
$\mu(\sigma;f_1,\ldots,f_t)$.  For arrows $u_i:f_i\to f_i'$ and the unique
arrow $\sigma\to\tau$ in $\cD(t)$, the corresponding arrow undoes the
output-block permutation for $\sigma$, applies $\bigsqcup_iu_i$, and then
applies the output-block permutation for $\tau$.  This is the standard
action of the Barratt--Eccles operad on a permutative category
\cite{May74}, applied to $\dS_+$ and transported to its undercategories.

\begin{lemma}\label{a:bimodule}
With the above actions, $\cF$ is a left $\cD$-module and a right
$\As$-module in the category of small categories, and the two actions
commute.  Moreover, $\pi:\cF\to\cD$ is a map of $(\cD,\As)$-bimodules,
where the right action on $\cD$ is induced by $\As\to\cD$: explicitly,
\begin{align}
 \pi_K(f g_{\boldsymbol a})
 &=\pi_r(f)\circ(a_1,\ldots,a_r),\label{a:right-identity}\\
 \pi_{\sum_i r_i}\,\mu(\sigma;f_1,\ldots,f_t)
 &=\sigma\circ\bigl(\pi_{r_1}(f_1),\ldots,\pi_{r_t}(f_t)\bigr).
 \label{a:left-identity}
\end{align}
\end{lemma}

\begin{proof}
For the right action, the associativity, unit and equivariance identities
express the associativity of substituting words for letters.  For the left
action, they are the standard identities for the action of $\cD$ on the
permutative category $\dS_+$: reordering lists of blocks in two stages is
the same as reordering the flattened list.  The two actions commute because
precomposition on the inputs commutes with disjoint union and with
permutation of output blocks.  To see \eqref{a:right-identity}, note that
the word associated to $fg_{\boldsymbol a}$ is obtained from the word
$\pi_r(f)$ by replacing its letter $i$ by the ordered $i$th block $a_i$.
Similarly, the word associated to $\mu(\sigma;f_1,\ldots,f_t)$ is the
concatenation of the words $\pi_{r_i}(f_i)$ in the order prescribed by
$\sigma$, which gives \eqref{a:left-identity}.  The corresponding
identities on arrows hold automatically, since each $\cD(r)$ is chaotic.
\end{proof}

\subsection{The symmetric bar complex of a tensor algebra}

Let
\[
 \DMod(r):=k[\Nv\cD(r)],\qquad
 \widetilde{\cF}(r):=k[\Nv\cF(r)]
\]
be the simplicial $k$-modules spanned by the nerves of $\cD(r)$ and
$\cF(r)$.  The operad $\DMod$ is the simplicial Barratt--Eccles operad of
\cite[Remark~2.8]{Au2}.  For a $k$-module $V$, set
\[
 \D(V):=\bigoplus_{r\geq0}
          \DMod(r)\otimes_{k[\Sigma_r]}V^{\otimes r},
 \qquad
 \bF(V):=\bigoplus_{r\geq0}
          \widetilde{\cF}(r)\otimes_{k[\Sigma_r]}V^{\otimes r}.
\]
The first formula agrees with \eqref{eq:D-introduction}; we use the same
notation $\D$ for the free $\DMod$-algebra monad on simplicial
$k$-modules.  Let $T(V)=\bigoplus_{r\geq0}V^{\otimes r}$ be the tensor
algebra monad.  Lemma~\ref{a:bimodule} gives $\bF$ a right $T$-action,
gives each $\bF(V)$ a $\DMod$-algebra structure, and gives a natural
transformation
\begin{equation}\label{a:pi-functors}
 \pi_V:\bF(V)\longrightarrow\D(V)
\end{equation}
which preserves both structures.

The extended symmetric bar construction of $A$ is the functor
\[
 B_{\mathrm{sym},+}A:\dS_+\longrightarrow\Mod_k,
 \qquad \underline r\longmapsto A^{\otimes r},
\]
where an ordered-fiber map multiplies the entries in each ordered fiber; an
empty fiber contributes $1_A$.  Its simplicial replacement is the
simplicial $k$-module $\HS(A)$ with
\begin{equation}\label{a:category-bar}
 \HS(A)_q=
 \bigoplus_{\underline{r_0}\xrightarrow{f_1}\cdots
                  \xrightarrow{f_q}\underline{r_q}}
                 A^{\otimes r_0}.
\end{equation}
The zeroth face applies $B_{\mathrm{sym},+}A(f_1)$, the interior faces
compose arrows, and the last face discards the last arrow; the degeneracies
insert identities.  By \cite[Theorem~31]{Au1}, the homology of $\HS(A)$ is
the symmetric homology of $A$:
\[
 H_*[N\HS(A)]\cong\HS_*(A).
\]
This justifies our notation.  To avoid confusion, we write $\HS(A)_q$ for the module of $q$-simplices of $\HS(A)$ and reserve the notation $\HS_q(A)$ for the homology groups. Equivalently, $\HS(A)$ can be written as the coend
\begin{equation}\label{a:coend}
 \HS(A)=
 k[\Nv(-\backslash\dS_+)]\otimes_{\dS_+}B_{\mathrm{sym},+}A
\end{equation}
(cf.~\cite[Lemma~3.2]{BR23}).  Indeed, a $q$-simplex before taking the
coend is a diagram
$\underline r\xrightarrow{f_0}\underline{r_0}
\xrightarrow{f_1}\cdots\xrightarrow{f_q}\underline{r_q}$
together with an element of $A^{\otimes r}$, and the coend relation
replaces $f_0$ by the identity on $\underline{r_0}$ while applying
$B_{\mathrm{sym},+}A(f_0)$ to the coefficient.

Every morphism in $\dS_+$ is an order-preserving (block-folding) map
preceded by a permutation of inputs.  Thus the coend relations in
\eqref{a:coend} are exactly the symmetric-group relations and the relations
identifying the right $T$-action with evaluation in $A$.  In other words,
$\HS(A)$ is the reflexive coequalizer
\begin{equation}\label{a:relative-composition}
 \HS(A)=
 \operatorname{coeq}\bigl(
   \bF(TA)\ \rightrightarrows\ \bF(A)\bigr),
\end{equation}
where the arrows are the right $T$-action and $\bF$ applied to the
multiplication $TA\to A$.  By Lemma~\ref{a:bimodule}, the left
$\DMod$-action descends through these relations and makes $\HS(A)$ a
simplicial $\DMod$-algebra.  Explicitly, the action concatenates the
diagrams in \eqref{a:coend} and permutes their output blocks; this is
Ault's $E_\infty$-structure on the symmetric bar complex
\cite[Sections~3.2--3.4]{Au2}.

\begin{lemma}\label{a:free-algebra}
For every $k$-module $V$, there is a natural isomorphism of simplicial
$\DMod$-algebras
\[
 \alpha_V:\bF(V)\xrightarrow{\ \cong\ }\HS(TV).
\]
Under these isomorphisms, the map $\HS(TTV)\to\HS(TV)$ induced by
$\mu_T:TTV\to TV$ corresponds to the right $T$-action
$\bF(TV)\to\bF(V)$.
\end{lemma}

\begin{proof}
For a simplex represented by $f_0:\underline r\to\underline{r_0}$ followed
by $f_1,\ldots,f_q$, and a tensor $v_1\otimes\cdots\otimes v_r$, define
$\alpha_V$ by keeping the chain $f_1,\ldots,f_q$ and labeling its $i$th
initial input with the word
\[
 \prod_{j\in f_0^{-1}(i)}v_j\ \in TV,
\]
with the order prescribed by $f_0$.  Empty fibers give the empty word.
This respects input relabeling, multilinearity, and the simplicial
operators.  Conversely, expand
\[
 (TV)^{\otimes r_0}
 =\bigoplus_{\ell_1,\ldots,\ell_{r_0}\geq0}
       V^{\otimes(\ell_1+\cdots+\ell_{r_0})}.
\]
On the summand indexed by $(\ell_1,\ldots,\ell_{r_0})$, prepend to the
chain the order-preserving map
$\underline{\sum_i\ell_i}\to\underline{r_0}$ with fibers of sizes
$\ell_1,\ldots,\ell_{r_0}$, and retain the coefficient tensor.  This is
inverse to $\alpha_V$, since every morphism in $\dS_+$ factors uniquely as
such an order-preserving map after a permutation of inputs.  (Note that
$V$ is not required to be free.)

Concatenating diagrams and reordering output blocks commutes with this
expansion of words; hence $\alpha_V$ preserves the left $\DMod$-actions.
Finally, $\mu_T$ concatenates the words within each word.  On the expanded
diagram this is precisely precomposition with the corresponding
order-preserving map, which is the right $T$-action of
Lemma~\ref{a:bimodule}.
\end{proof}

\begin{lemma}\label{a:aritywise-equivalence}
For every $k$-module $V$, the map $\pi_V:\bF(V)\to\D(V)$ is a weak
equivalence of simplicial $k$-modules.
\end{lemma}

\begin{proof}
The category $\cF(r)$ has an initial object
$\mathrm{id}_{\underline r}$, and $\cD(r)$ is chaotic; hence the nerves of
both categories are contractible.  The $\Sigma_r$-action on the objects of
$\cF(r)$ is free: an input relabeling that preserves a map together with
its ordered fibers fixes every input.  It follows that $\Sigma_r$ acts
freely on the nondegenerate simplices of $\Nv\cF(r)$, and the same is true
for $\Nv\cD(r)$.  Consequently, the normalized chain complexes
\[
 N\widetilde{\cF}(r)\longrightarrow k,
 \qquad N\DMod(r)\longrightarrow k
\]
are resolutions of the trivial $k[\Sigma_r]$-module by free
$k[\Sigma_r]$-modules, and $N\pi_r$, being a map of such resolutions, is a
chain homotopy equivalence over $k[\Sigma_r]$.  Tensoring with
$V^{\otimes r}$ over $k[\Sigma_r]$ preserves chain homotopy equivalences
(no flatness of $V$ is needed), and normalization commutes with this
tensoring, since the quotient by degenerate simplices commutes with right
exact functors.  Taking the direct sum over $r$ finishes the proof.
\end{proof}

As a consequence of Lemmas~\ref{a:free-algebra}
and~\ref{a:aritywise-equivalence}, we can compute the symmetric homology of
tensor algebras.

\begin{corollary}\label{a:free-homology}
For every $k$-module $V$, there are natural weak equivalences of simplicial
$\DMod$-algebras
\begin{equation}\label{eq:free-zigzag}
 \HS(TV)\xleftarrow{\ \cong\ }\bF(V)\xrightarrow{\ \simeq\ }\D(V).
\end{equation}
Consequently, there are natural isomorphisms
\begin{equation}\label{eq:free-homology}
 \HS_*(TV)\cong H_*[N\D(V)]
 \cong\bigoplus_{r\geq0}H_*(\Sigma_r,V^{\otimes r}),
\end{equation}
the first of which is an isomorphism of graded commutative algebras.
\end{corollary}

\begin{proof}
The first claim is a restatement of Lemmas~\ref{a:free-algebra}
and~\ref{a:aritywise-equivalence}; note that $\pi_V$ preserves the
$\DMod$-actions by \eqref{a:left-identity}.  The second isomorphism in
\eqref{eq:free-homology} holds because $N\DMod(r)$ is a free
$k[\Sigma_r]$-resolution of $k$.
\end{proof}

When $V$ is a free $k$-module, Corollary~\ref{a:free-homology} is due to
Fiedorowicz and Ault (see \cite[Theorem~1]{AF07} and its proof in 
\cite[Lemmas~33 and~36]{Au1}).

\begin{corollary}\label{a:one-variable}
For every commutative ring $k$,
\begin{equation}\label{eq:one-variable}
 \HS_*(k[t])\cong\bigoplus_{r\geq0}H_*(\Sigma_r,k),
\end{equation}
where the $r$-th summand has monomial weight $t^r$.  In particular,
\[
 \HS_1(k[t])_{t^r}\cong
 \begin{cases}
  0,&r=0,1,\\
  k/2k,&r\geq2.
 \end{cases}
\]
\end{corollary}

\begin{proof}
Take $V=kt$ in Corollary~\ref{a:free-homology}: the action of $\Sigma_r$ on
$V^{\otimes r}$ is trivial.  By the universal coefficient theorem,
$H_1(\Sigma_r,k)\cong H_1(\Sigma_r,\Z)\otimes_\Z k$, and the abelianization
of $\Sigma_r$ is trivial for $r=0,1$ and is $\Z/2$ for $r\geq2$.
\end{proof}

The last statement of Corollary~\ref{a:one-variable} agrees with
\cite[Conjecture~94]{Au1}, which was verified in \cite{Au1} for $k=\Z$ and
$r\leq18$.  It also exhibits the simplest difference between symmetric
homology and representation homology (cf.~\cite[Remark~1.1]{BR23}):
since $k[t]=T(kt)$ is a cofibrant simplicial algebra,
$\HR_*(k[t],k)=k[t]$ is concentrated in degree zero.

\subsection{The canonical resolution and the proof of Theorem~\ref{main:A}}

We write $B^{\mathrm s}(\D,T,A)$ for the diagonal of the bisimplicial
$k$-module
\[
 B_{p,q}(\D,T,A)=\D_q(T^pA),
\]
where the outer faces and degeneracies are those of the two-sided bar
construction, and the right $T$-action on $\D$ is induced by
$\As\to\cD$.  There is an analogous construction
$B^{\mathrm s}(\bF,T,A)$ that uses the right $T$-action on $\bF$.  Both
diagonals are simplicial $\DMod$-algebras.

\begin{proposition}\label{a:comparison}
For every associative unital $k$-algebra $A$, there is a natural zigzag of
weak equivalences of simplicial $\DMod$-algebras
\begin{equation}\label{a:zigzag}
 \HS(A)
 \xleftarrow{\ \simeq\ }B^{\mathrm s}(\bF,T,A)
 \xrightarrow{\ \simeq\ }B^{\mathrm s}(\D,T,A).
\end{equation}
\end{proposition}

\begin{proof}
Consider the canonical augmented simplicial algebra
\[
 P_\bullet=B_\bullet(T,T,A)\longrightarrow A,
 \qquad P_p=T^{p+1}A.
\]
After forgetting to $k$-modules, it has an extra degeneracy
\[
 s_{-1}=\eta_{T^{p+1}A}:P_p\longrightarrow P_{p+1}\quad(p\geq0),
 \qquad
 s_{-1}=\eta_A:A\longrightarrow P_0,
\]
given by inserting the unit of the monad $T$ on the outside.  These maps
are $k$-linear, although they are not algebra maps.  The unit identities
for $T$ and the naturality of $\eta$ give
\[
 d_0s_{-1}=\mathrm{id},\qquad
 d_{i+1}s_{-1}=s_{-1}d_i,\qquad
 s_{i+1}s_{-1}=s_{-1}s_i,\qquad
 s_0s_{-1}=s_{-1}s_{-1},
\]
whenever these expressions are defined.  For every $r\geq0$, the maps
$s_{-1}^{\otimes r}$ satisfy the same identities on
$P_\bullet^{\otimes r}\to A^{\otimes r}$.  Thus each augmented simplicial
module $P_\bullet^{\otimes r}\to A^{\otimes r}$ is split, and hence is a
weak equivalence, whether or not $A$ is flat.

Now, fix $q\geq0$.  By \eqref{a:category-bar},
$\HS(P_\bullet)_q\to\HS(A)_q$ is a direct sum, indexed by chains in
$\dS_+$, of the above split augmented simplicial modules.  It is therefore
a weak equivalence in the $P$-direction for each $q$, and passing to the
diagonals gives a weak equivalence
\begin{equation}\label{a:resolution-comparison}
 \operatorname{diag}\HS(P_\bullet)\xrightarrow{\ \simeq\ }\HS(A).
\end{equation}
(Note that we use the contraction $s_{-1}$ only for fixed $q$: it does not
commute with the faces of $\HS(P_p)$, which involve the multiplication of
$P_p$.)  Next, Lemma~\ref{a:free-algebra} identifies
\[
 \HS(P_p)=\HS(T(T^pA))\cong\bF(T^pA).
\]
These identifications are compatible with all outer faces and
degeneracies: for the zeroth outer face, this is the last assertion of
Lemma~\ref{a:free-algebra}, and for the others, it follows from the
naturality of $\alpha_V$ in $V$.  Hence
$\operatorname{diag}\HS(P_\bullet)=B^{\mathrm s}(\bF,T,A)$, and
\eqref{a:resolution-comparison} is the left arrow in \eqref{a:zigzag}.

Since $\pi$ is a map of right $T$-modules, the maps
\[
 \pi_{T^pA}:\bF(T^pA)\longrightarrow\D(T^pA),\qquad p\geq0,
\]
form a map of bisimplicial modules: the identity
\eqref{a:right-identity} takes care of the zeroth outer face, and the
other faces and all degeneracies commute with $\pi$ by naturality.  By
Lemma~\ref{a:aritywise-equivalence}, each $\pi_{T^pA}$ is a weak
equivalence.  Passing to the diagonals gives the right arrow in
\eqref{a:zigzag}.

Finally, the map \eqref{a:resolution-comparison} is induced by the algebra
maps $P_p\to A$, so it preserves the left $\DMod$-actions.  The right
arrow in \eqref{a:zigzag} preserves them by \eqref{a:left-identity}, and
the identifications of Lemma~\ref{a:free-algebra} are isomorphisms of
$\DMod$-algebras.  Thus \eqref{a:zigzag} is a zigzag of simplicial
$\DMod$-algebras.
\end{proof}

\begin{proof}[Proof of Theorem~\ref{main:A}]
Applying the normalization functor $N$, with its shuffle maps, to
\eqref{a:zigzag} gives a natural zigzag of quasi-isomorphisms of algebras
over the chain Barratt--Eccles operad $\cE=N\DMod$:
\[
 N\HS(A)\,\simeq\,N B^{\mathrm s}(\D,T,A)=:B(\D,T,A).
\]
Taking homology, we get the isomorphism \eqref{eq:main-A}.  Since
\eqref{a:zigzag} is a zigzag of $E_\infty$-algebras, this isomorphism
preserves the Pontryagin product on $\HS_*(A)$ defined in \cite{Au2}, as
well as the Dyer--Lashof operations when $k=\mathbb F_p$.
\end{proof}

Note that, for a $k$-module $V$, normalization identifies $N\D(V)$ with
the free $\cE$-algebra $\E(V)$ generated by $V$, and by the
Eilenberg--Zilber Theorem, the complex $B(\D,T,A)$ is naturally
quasi-isomorphic to the total complex of the bicomplex obtained by
normalizing $B_{\bullet,\bullet}(\D,T,A)$ in each simplicial direction.
The latter is the complex that appears in \cite[Theorem~8]{AF07}.

\begin{remark}\label{a:monoids}
For a discrete monoid $M$, the symmetric bar construction of $A=k[M]$ is
the linearization of a functor $\Bsym M:\dS\to\mathrm{Set}$, so that
$\HS_*(k[M])\cong H_*(\hocolim_{\dS}\Bsym M;k)$.  In this case,
Proposition~\ref{a:comparison} is essentially the theorem of Fiedorowicz
proved in \cite[Lemma~36 and Theorem~38]{Au1}: the complex
$B(\D,T,k[M])$ is the chain complex of the two-sided bar construction
$B(\mathcal D_+,J,M)$, where $J$ is the free monoid monad and
$\mathcal D_+X=\coprod_{r\geq0}E_\bullet\Sigma_r\times_{\Sigma_r}X^r$ is
the free $E_\infty$-space monad on (simplicial) sets.  The
proof of Proposition~\ref{a:comparison} gives this comparison directly at
the level of $E_\infty$-algebras and applies to algebras without a
multiplicative basis.
\end{remark}

\section{Derived \texorpdfstring{$E_\infty$}{E-infinity}-ification}
\label{sec:derived-comparison}\label{sec:derived}

In this section, we interpret the bar construction $B(\D,T,A)$ as a derived
change of operads and prove Theorem~\ref{main:B}.

\subsection{Change of operads and the bar construction}

The chain Barratt--Eccles operad $\cE=N\DMod$ consists of complexes
$\cE(r)$ of free $k[\Sigma_r]$-modules such that $\cE(r)\to k$ is a
quasi-isomorphism for every $r\geq0$.  The free $\cE$-algebra on a chain
complex $W$ is
\[
 \E(W)=\bigoplus_{r\geq0}\cE(r)\otimes_{k[\Sigma_r]}W^{\otimes r}.
\]
There are natural maps of operads $\As\to\cE\to\Com$, where the first
includes the degree-zero permutations and the second is the augmentation
\cite{BF}.  The categories of associative DG algebras and of
$\cE$-algebras carry the usual model structures, in which the weak
equivalences are the quasi-isomorphisms (see \cite[Section~4.6.3]{BM}
and \cite[Sections~12.3 and~12.5]{Fr}); the corresponding semi-model
structures would also suffice for our purposes.  Restriction along $\As\to\cE$ preserves
fibrations and weak equivalences.  Its left adjoint
\[
 R\longmapsto\cE\circ_{\As}R
\]
is therefore a left Quillen functor, and we define its derived functor by
$\Linf(R):=\cE\circ_{\As}P$, where $P\xrightarrow{\sim}R$ is a cofibrant
replacement of $R$ in associative DG algebras.  Note that
$\cE\circ_{\As}T(W)=\E(W)$, and the functor $\cE\circ_{\As}(\,\text{--}\,)$
preserves free cell attachments.

Now, for a non-negatively graded associative DG algebra $R$, we write
\[
 \mathbb B_{\mathrm{dg}}(R):=
 \operatorname{Tot}N_p\bigl[\E(T^pR)\bigr]
\]
for the (direct sum) total complex of the two-sided bar construction of
$R$, normalized in the bar direction.  It is an $\cE$-algebra, with the
usual shuffle action on total complexes.  For an ordinary algebra $A$, the
Eilenberg--Zilber Theorem gives a natural quasi-isomorphism of
$\cE$-algebras between $\mathbb B_{\mathrm{dg}}(A)$ and the complex
$B(\D,T,A)$ of Section~\ref{a:section}.

\begin{lemma}\label{lem:flat-bar-invariance}
The functor $\mathbb B_{\mathrm{dg}}$ preserves quasi-isomorphisms between
non-negatively graded DG algebras whose underlying complexes are
degreewise flat over $k$.
\end{lemma}

\begin{proof}
Tensor powers preserve quasi-isomorphisms between bounded-below complexes
of flat modules; hence so does every iterate $T^p$ of the tensor algebra
functor.  For each $r$, the complex $\cE(r)$ is bounded below and
degreewise free over $k[\Sigma_r]$; consequently, the functor
$\cE(r)\otimes_{k[\Sigma_r]}(\,\text{--}\,)$ preserves quasi-isomorphisms
of bounded-below complexes of $k[\Sigma_r]$-modules.  It follows that
$\E(T^pR)\to\E(T^pR')$ is a quasi-isomorphism in every bar degree $p$, and
the first-quadrant spectral sequence of the total complex finishes the
proof.
\end{proof}

\begin{proposition}\label{prop:flat-derived-identification}
Let $R$ be a non-negatively graded associative DG algebra whose underlying
complex is degreewise flat over $k$.  Then there is a natural isomorphism
\[
 \mathbb B_{\mathrm{dg}}(R)\cong\Linf(R)
\]
in the homotopy category of $\cE$-algebras.  In particular,
$B(\D,T,A)\cong\Linf(A)$ for any $k$-flat algebra $A$.
\end{proposition}

\begin{proof}
Choose a cofibrant replacement $P\xrightarrow{\sim}R$ in associative DG
algebras.  We may take $P$ to be semi-free, so that its underlying complex
is degreewise projective over $k$.  Lemma~\ref{lem:flat-bar-invariance}
then gives a quasi-isomorphism of $\cE$-algebras
\[
 \mathbb B_{\mathrm{dg}}(P)
 \xrightarrow{\sim}\mathbb B_{\mathrm{dg}}(R).
\]
On the other hand, regard $\cE$ as a right $\As$-module via the map
$\As\to\cE$.  Both operads $\As$ and $\cE$ are $\Sigma$-cofibrant.  The
comparison theorem for two-sided bar constructions
\cite[Theorems~17.2.5 and~17.2.7]{Fr}, applied to the cofibrant
$\As$-algebra $P$, then gives an identification
\[
 \mathbb B_{\mathrm{dg}}(P)
 \simeq\cE\circ_{\As}P
 =\Linf(R),
\]
which is compatible with the $\cE$-algebra structures.  Together with
the quasi-isomorphism above, this gives the result.
\end{proof}

Theorem~\ref{main:B} follows from
Proposition~\ref{prop:flat-derived-identification} and
Theorem~\ref{main:A}.

\subsection{A non-flat example}
The next example shows that the flatness assumption in
Theorem~\ref{main:B} cannot be dropped.

\begin{example}
\label{ex:nonflat-derived-discrepancy}
\label{d:nonflat}
Take $k=\Z$ and $A=\mathbb F_2$.  Since
$\mathbb F_2\otimes_\Z\mathbb F_2\cong\mathbb F_2$, the symmetric bar
construction $\Bsym\mathbb F_2$ is the constant $\dS$-module $\mathbb F_2$.
The nerve of $\dS$ is contractible \cite[Lemma~18]{Au1}; hence
$\HS_*(\mathbb F_2)\cong\mathbb F_2$ is concentrated in degree $0$, and by
Theorem~\ref{main:A}, so is the homology of
$B(\D,T,\mathbb F_2)$.

On the other hand, we claim that
\begin{equation}\label{eq:nonflat-homology}
 H_n[\Linf(\mathbb F_2)]\cong
 \begin{cases}
  \mathbb F_2,&n=0,\\
  0,&n=1,2,\\
  \mathbb F_2,&n=3.
 \end{cases}
\end{equation}
To see this, write $X:=\Linf(\mathbb F_2)$ for the $E_\infty$-ification
over $\Z$.  Derived scalar extension commutes with derived change of
operads, since the corresponding underived left adjoints commute and
$\cE_{\Z}\otimes_{\Z}\mathbb F_2=\cE_{\mathbb F_2}$.  Hence
\[
 X\otimes_{\Z}^{\bL}\mathbb F_2
 \,\simeq\,
 \Linf^{\mathbb F_2}
       (\mathbb F_2\otimes_{\Z}^{\bL}\mathbb F_2),
\]
where $\Linf^{\mathbb F_2}$ stands for the $E_\infty$-ification over
$\mathbb F_2$.  As an associative DG algebra, the derived tensor product
$\mathbb F_2\otimes_{\Z}^{\bL}\mathbb F_2$ is represented by the exterior
algebra $\Lambda_{\mathbb F_2}(e)$ on one generator of degree $1$: this
follows from the $\Z$-free resolution
$(\Lambda_{\Z}(e),\,de=2)\xrightarrow{\sim}\mathbb F_2$.  The cobar
construction of the Koszul dual coalgebra gives a semi-free resolution of
$\Lambda_{\mathbb F_2}(e)$:
\[
 R=T(v_1,v_2,\ldots),\qquad
 |v_j|=2j-1,\qquad
 dv_j=\sum_{a+b=j}v_av_b.
\]
Thus $X\otimes_{\Z}^{\bL}\mathbb F_2$ is represented by the
$\cE$-algebra $\cE_{\mathbb F_2}\circ_{\As}R$, which is the free
$\cE$-algebra on $v_1,v_2,\ldots$ with the above differential on
generators.  Give $v_j$ weight $j$.  The differential preserves weights,
and an element of weight $w$ has degree at least $w$.  In weight two, the
underlying complex is
\[
 \bigl(\cE_{\mathbb F_2}(2)
      \otimes_{\mathbb F_2[\Sigma_2]}
      (\mathbb F_2v_1)^{\otimes2}\bigr)
 \oplus\mathbb F_2v_2,
 \qquad dv_2=v_1^2.
\]
The first summand is isomorphic to $C_\bullet(B\Sigma_2;\mathbb F_2)[2]$:
it has one generator in every degree $\geq2$ and zero differential.  The
generator $v_2$ kills the class $v_1^2$ of degree $2$, while the class of
degree $3$ in the first summand survives.  In weight three, the only
element of degree $3$ is $v_1^3=d(v_1v_2)$.  Hence
\[
 H_n(X\otimes_{\Z}^{\bL}\mathbb F_2)\cong
 \mathbb F_2,\ \mathbb F_2,\ 0,\ \mathbb F_2
 \qquad\text{for}\quad n=0,1,2,3,
\]
the classes of degree $0$, $1$ and $3$ having weight $0$, $1$ and $2$,
respectively.  Now, $H_*(X)$ is a module over
$H_0(X)\cong(\mathbb F_2)_{\mathrm{ab}}=\mathbb F_2$, so that each
$H_n(X)$ is an $\mathbb F_2$-vector space, and the universal coefficient
theorem gives
$H_n(X\otimes_{\Z}^{\bL}\mathbb F_2)\cong H_n(X)\oplus H_{n-1}(X)$ for
all $n$.  By induction on $n$, this implies \eqref{eq:nonflat-homology}.

Thus, for $A=\mathbb F_2$, the isomorphisms
\eqref{eq:derived-introduction} and \eqref{eq:HS-Linf-introduction} fail:
the first discrepancy between $\HS_*(\mathbb F_2)$ and
$H_*[\Linf(\mathbb F_2)]$ occurs in degree $3$.  We emphasize that this
example distinguishes the derived $E_\infty$-ification from the bar
construction $B(\D,T,A)$; it is not a counterexample to {Theorem~\ref{main:A}}.
\end{example}

\section{The \texorpdfstring{$E_\infty$}{E-infinity}-ification of polynomial algebras}
\label{k:section}\label{sec:koszul}

In this section, we compute the derived $E_\infty$-ification of the
polynomial algebra $k[x_1,\ldots,x_n]$ over an arbitrary commutative ring
$k$ and prove Theorem~\ref{main:poly}.  The relevant property of its Koszul
dual coalgebra is, in addition to graded cocommutativity, the existence of
a squarefree multigrading.  This property will allow us to trivialize the
cobar differential one generator at a time.

\subsection{The Koszul resolution over an arbitrary ring}

Let $V=\bigoplus_{i=1}^n kx_i$ and $A=\Sym_k(V)=k[x_1,\ldots,x_n]$.  Let
$C=\Lambda^c(sV)$ denote the exterior coalgebra on $V$ placed in
homological degree $1$.  Thus $C$ has a basis $c_I$, indexed by subsets
$I\subseteq\{1,\ldots,n\}$, with
\[
 |c_I|=|I|,\qquad \operatorname{wt}(c_I)=\mathbf1_I
 :=\sum_{i\in I}e_i\in\N^n,\qquad c_\varnothing=1.
\]
The coalgebra $C$ has zero differential, and its coproduct is given by
\begin{equation}\label{k:exterior-coproduct}
 \Delta(c_I)=\sum_{J\sqcup K=I}\epsilon(J,K)\,c_J\otimes c_K,
 \qquad
 \epsilon(J,K)=(-1)^{\#\{(j,k)\in J\times K\,:\,j>k\}}.
\end{equation}
Write $\bar C=\ker(C\to k)$ and $\xi_I=s^{-1}c_I$ for $I\ne\varnothing$.
We use the following sign convention for the cobar construction:
\begin{equation}\label{k:cobar-convention}
 d(s^{-1}c)=-s^{-1}(dc)
       +\sum_{\bar\Delta(c)=\sum c'\otimes c''}
             (-1)^{|c'|}(s^{-1}c')(s^{-1}c'').
\end{equation}
Thus $\Omega C=T(s^{-1}\bar C)$ is the free algebra on the generators
$\xi_I$ of degree $|I|-1$, with differential
\begin{equation}\label{k:cobar-exterior}
 d\xi_I=
 \sum_{\substack{J\sqcup K=I\\J,K\ne\varnothing}}
      (-1)^{|J|}\epsilon(J,K)\,\xi_J\xi_K.
\end{equation}
For example, $d\xi_{\{i\}}=0$ and
$d\xi_{\{i,j\}}=-[\xi_{\{i\}},\xi_{\{j\}}]$ for $i<j$.

\begin{proposition}\label{k:integral-resolution}
For every commutative ring $k$, the algebra map
\begin{equation}\label{k:resolution-map}
 \rho:\Omega C\longrightarrow A,
 \qquad
 \rho(\xi_{\{i\}})=x_i,\qquad
 \rho(\xi_I)=0\quad (|I|>1),
\end{equation}
is a quasi-isomorphism.  It is a semi-free resolution of $A$ in the
category of associative DG $k$-algebras, and it preserves the
$\N^n$-grading.
\end{proposition}

\begin{proof}
The map $\rho$ is a morphism of DG algebras: by \eqref{k:cobar-exterior},
$\rho(d\xi_{\{i,j\}})=-[x_i,x_j]=0$, and if $|I|\geq3$, every term of
$d\xi_I$ contains a factor $\xi_J$ with $|J|>1$.  It preserves the
$\N^n$-grading, and in each multidegree $\alpha\in\N^n$, both
$(\Omega C)_\alpha$ and $A_\alpha$ are bounded complexes of free
$k$-modules of finite rank.  Moreover, $\Omega C$, $A$ and $\rho$ are
obtained by extension of scalars from the corresponding objects defined
over $\Z$.  Since a quasi-isomorphism between bounded complexes of free
abelian groups is a chain homotopy equivalence, it suffices to prove the
claim for $k=\Z$.  In that case, the mapping cone of $\rho$ in multidegree
$\alpha$ is a bounded complex $M$ of finitely generated free abelian
groups.  By the universal coefficient theorem,
$H_i(M)\otimes\mathbb F_p$ embeds in $H_i(M\otimes\mathbb F_p)$; since
the groups $H_i(M)$ are finitely generated, $M$ is acyclic, provided
$M\otimes\mathbb F_p$ is acyclic for every prime $p$.  Thus, we may assume that $k$ is a field.  Over a field, the symmetric
algebra $A=\Sym_k(V)$ is Koszul, with Koszul dual coalgebra
$C=\Lambda^c(sV)$ --- the corresponding Koszul complex $A\otimes C$ is the
classical Koszul resolution of $k$ over $A$ --- and $\rho$ is the
associated quasi-isomorphism from the cobar construction of $C$ to $A$
(see \cite[Theorem~3.4.6]{LV}; different sign conventions for the cobar
construction give isomorphic DG algebras).

Finally, \eqref{k:cobar-exterior} expresses the differential of each
$\xi_I$ in terms of generators indexed by proper subsets of $I$.  Hence,
adjoining the generators in increasing order of $|I|$ exhibits $\Omega C$
as a semi-free (and therefore cofibrant) associative DG algebra.
\end{proof}

\subsection{Squarefree weights and free \texorpdfstring{$\cE$}{E}-algebras}

Let $\cE\to\Com$ denote the augmentation of the chain Barratt--Eccles
operad.  Recall that
$\Sym(W)=\bigoplus_{r\geq0}(W^{\otimes r})_{\Sigma_r}$ denotes the free
algebra over the graded commutative operad, where the symmetric groups act
with Koszul signs.  (In particular, there is no additional relation forcing
squares of odd elements to vanish in characteristic two.)

\begin{lemma}\label{k:squarefree-augmentation}
Let $W$ be a non-negatively graded free $k$-module with zero differential
and a homogeneous basis whose multidegrees are nonzero elements of
$\{0,1\}^n$.  For each squarefree multidegree $\alpha\in\{0,1\}^n$, the
augmentation $\cE\to\Com$ induces a quasi-isomorphism
\begin{equation}\label{k:weight-augmentation}
 q_\alpha:\E(W)_\alpha\xrightarrow{\ \sim\ }\Sym(W)_\alpha.
\end{equation}
\end{lemma}

\begin{proof}
Consider a tensor of basis elements of $W$ with total multidegree
$\alpha$.  Their supports must be pairwise disjoint; in particular, no
basis element is repeated.  The action of $\Sigma_r$ on the orbit of this
ordered tensor therefore has trivial stabilizers, and the $k$-span of the
orbit, with its Koszul signs, is a copy of the regular representation
$k[\Sigma_r]$, shifted by the sum of the degrees of the factors.  Its
contribution to \eqref{k:weight-augmentation} is a shifted copy of the
augmentation $\cE(r)\to k$, which is a quasi-isomorphism over any $k$.
Summing over the orbits proves the claim.
\end{proof}

We will use the following elementary change of generators.  If $B$ is a
DG $\cE$-algebra and $z\in B_{m-1}$ is a cycle, $m\geq1$, we write
\[
 B\langle w\mid dw=z\rangle
 :=B\amalg_{\E(k[m-1])}\E(D^m)
\]
for the $\cE$-algebra obtained from $B$ by freely attaching a generator
$w$ of degree $m$ with $dw=z$.  Here $D^m=(kw\xrightarrow{d}kz)$, and the
map $\E(k[m-1])\to B$ sends the generator to the cycle $z$.  As a graded
$\cE$-algebra, $B\langle w\mid dw=z\rangle$ is $B\amalg\E(kw)$.

\begin{lemma}\label{k:cell-substitution}
If $z=d\theta$ for some $\theta\in B_m$, then the maps that restrict to
the identity on $B$ and satisfy
\begin{align*}
 B\amalg\E(kv)&\,\rightarrow\, B\langle w\mid dw=z\rangle,
       &v&\mapsto w-\theta,\\
 B\langle w\mid dw=z\rangle&\,\rightarrow \,B\amalg\E(kv),
       &w&\mapsto v+\theta,
\end{align*}
where $|v|=m$ and $dv=0$, are mutually inverse isomorphisms of DG
$\cE$-algebras.  They preserve any multigrading for which $w$ and $\theta$
have the same multidegree.
\end{lemma}

\begin{proof}
The element $w-\theta$ is a cycle, and the element $v+\theta$ has
differential $z$.  Hence, both maps are well defined by the universal
property of free attachments, and their composites fix $B$ and the
adjoined generators.
\end{proof}

\begin{theorem}\label{k:squarefree-cobar}
Let $C$ be a coaugmented graded coalgebra with zero differential, with
$\bar C$ concentrated in positive degrees.  Assume that $\bar C$ has a
homogeneous $k$-basis with nonzero squarefree $\N^n$-weights, that its
coproduct preserves these weights, and that $C$ is graded cocommutative.
Then there is a weight-preserving isomorphism of DG $\cE$-algebras
\begin{equation}\label{k:split-cobar}
 \cE\circ_{\As}\Omega C\,\cong\,\E(s^{-1}\bar C),
\end{equation}
where the generators on the right have zero differential.  Consequently,
if $\Omega C\xrightarrow{\sim}A$ is a quasi-isomorphism of DG algebras,
then
\begin{equation}\label{k:derived-squarefree}
 \Linf(A)\cong\E(s^{-1}\bar C)
\end{equation}
in the homotopy category of $\cE$-algebras.
\end{theorem}

\begin{proof}
Write $c_a$ for the elements of the given basis of $\bar C$, and
$\xi_a=s^{-1}c_a$.  Every term $c_b\otimes c_c$ in $\bar\Delta(c_a)$ has
factors whose nonempty supports are disjoint proper subsets of the support
of $c_a$.  In particular, there are no diagonal terms $c_b\otimes c_b$.
If
\[
 \bar\Delta(c_a)=\sum_{b,c}\lambda_{bc}\,c_b\otimes c_c,
\]
graded cocommutativity says that
$\lambda_{cb}=(-1)^{|c_b||c_c|}\lambda_{bc}$.  Pairing the terms with
indices $(b,c)$ and $(c,b)$ in \eqref{k:cobar-convention}, we get
\begin{equation}\label{k:commutator-differential}
 d\xi_a=
 \sum_{\{b,c\}}(-1)^{|c_b|}\lambda_{bc}\,[\xi_b,\xi_c],
\end{equation}
where the sum is over unordered pairs, each written in a fixed order.
(Indeed, $|\xi_b||\xi_c|\equiv|c_b||c_c|+|c_b|+|c_c|+1\pmod2$.)

We proceed by induction on the size of the support, adjoining all
generators with a fixed support size at the same stage.  The degree $0$ generators have zero differential and are adjoined freely. Since the cobar
differential of a generator involves only generators of smaller support,
$\Omega C$ is semi-free.  The functor $\cE\circ_{\As}(\,\text{--}\,)$ is a
left adjoint that takes $T(W)$ to $\E(W)$; hence $\cE\circ_{\As}\Omega C$
is obtained by the same sequence of free attachments, performed in the
category of $\cE$-algebras.

Suppose that the $\cE$-subalgebra $B$ generated by the cells of smaller
support size has been identified, preserving weights, with $\E(W)$, where
$W$ is spanned by cycles $\eta_b$ of the same degrees and weights as the
$\xi_b$.  Let $\xi_a$ be a generator at the current stage, of weight
$\alpha$, and put $z_a:=d\xi_a\in B$.  This is a cycle of weight $\alpha$.
Consider the map of $\cE$-algebras
\[
 q:B\cong\E(W)\longrightarrow\Sym(W)
\]
induced by $\cE\to\Com$; it is a chain map, because the generators
$\eta_b$ are cycles.  By \eqref{k:commutator-differential}, $z_a$ is a sum
of graded commutators in $B$; hence $q(z_a)=0$, since $\Sym(W)$ is graded
commutative.  By Lemma~\ref{k:squarefree-augmentation}, $q$ is a
quasi-isomorphism in weight $\alpha$.  It follows that $z_a$ is a boundary
in $B_\alpha$: there is $\theta_a\in B_\alpha$ with $d\theta_a=z_a$.
Lemma~\ref{k:cell-substitution} then allows us to replace $\xi_a$ by the
cycle $\eta_a:=\xi_a-\theta_a$.  All generators at the current stage can
be treated simultaneously, because each $\theta_a$ belongs to $B$.  This
completes the induction and proves \eqref{k:split-cobar}.

Finally, since $\Omega C$ is cofibrant, $\cE\circ_{\As}\Omega C$ represents
$\Linf(\Omega C)$; if $\Omega C$ is a resolution of $A$, this gives
\eqref{k:derived-squarefree}.
\end{proof}

As a consequence of Proposition~\ref{k:integral-resolution} and
Theorem~\ref{k:squarefree-cobar}, we get

\begin{corollary}\label{k:polynomial-splitting}
For every commutative ring $k$ and $V=k^n$, there is an isomorphism in the
homotopy category of $\cE$-algebras
\begin{equation}\label{k:polynomial-formula}
 \Linf(k[x_1,\ldots,x_n])
 \cong
 \E\Bigl(\,\bigoplus_{i=1}^n\wedge^iV[i-1]\Bigr),
\end{equation}
which preserves the $\N^n$-gradings, where the generator of
$\wedge^iV[i-1]$ corresponding to a subset $I$ has homological degree
$|I|-1$ and multidegree $\mathbf1_I$.
\end{corollary}

\begin{proof}
The coproduct \eqref{k:exterior-coproduct} of the coalgebra
$C=\Lambda^c(sV)$ is graded cocommutative and preserves the (squarefree)
weights of the basis $\{c_I\}$.  Hence Theorem~\ref{k:squarefree-cobar}
applies, and
\[
 s^{-1}\bar C=\bigoplus_{\varnothing\ne I\subseteq\{1,\ldots,n\}}
                    k\,\xi_I
       \cong\bigoplus_{i=1}^n\wedge^iV[i-1].\qedhere
\]
\end{proof}

Corollary~\ref{k:polynomial-splitting}, together with
Theorem~\ref{main:A} and Theorem~\ref{main:B}, proves
Theorem~\ref{main:poly}.

\begin{remark}\label{k:integral-choices}
The isomorphism \eqref{k:polynomial-formula} is not canonical: it depends
on the choice of the elements $\theta_a$ in the proof of
Theorem~\ref{k:squarefree-cobar}.  For each $n$, these elements may be
chosen over $\Z$ and then extended to any $k$, which gives isomorphisms
\eqref{k:polynomial-formula} compatible with change of the ground ring.
\end{remark}

\begin{example}\label{k:two-variables}
To illustrate the proof of Theorem~\ref{k:squarefree-cobar}, consider the
case $n=2$.  The resolution $\Omega C$ of $k[x_1,x_2]$ is generated by
$\xi_1,\xi_2$ in degree $0$ and $\xi_{12}$ in degree $1$, with
$d\xi_{12}=-[\xi_1,\xi_2]$.  Let $e\in\cE(2)_1$ be the $1$-simplex of
$E_\bullet\Sigma_2$ with $de=\tau-1$, where $\tau\in\Sigma_2$ is the
transposition.  Then, in the $\cE$-algebra $\cE\circ_{\As}\Omega C$, we
have
\[
 d\bigl[e(\xi_1,\xi_2)\bigr]=\xi_2\xi_1-\xi_1\xi_2=d\xi_{12}.
\]
Thus the commutator $[\xi_1,\xi_2]$ is the boundary of a `$\cup_1$-product'
of $\xi_1$ and $\xi_2$, the element $\eta_{12}:=\xi_{12}-e(\xi_1,\xi_2)$
is a cycle, and $\cE\circ_{\As}\Omega C$ is the free $\cE$-algebra on the
cycles $\xi_1$, $\xi_2$ and $\eta_{12}$.

The squarefree condition is essential for this argument.  For example, let
$k=\mathbb F_2$ and $A=k[u]/(u^2)\cong\mathbb F_2[C_2]$.  The Koszul dual
coalgebra of $A$ is the tensor coalgebra $C=T^c(su)$; it has zero
differential and is graded cocommutative, since $2=0$ in $k$.  Its cobar
construction has generators $\xi_r$ of degree $r-1$, $r\geq1$, with
$d\xi_2=\xi_1^2$.  However, the square $\xi_1^2$ is not a boundary in
$\E(k\xi_1)$: the group $\Sigma_2$ does not act freely on
$\xi_1\otimes\xi_1$, and $\xi_1^2$ represents a nonzero class in
$H_0[\E(k\xi_1)]=k[\xi_1]$.  Accordingly,
$H_0[\Linf(A)]=A_{\mathrm{ab}}=k[u]/(u^2)$ is not isomorphic to
$H_0[\E(s^{-1}\bar C)]=k[\xi_1]$.  Thus, graded cocommutativity alone does
not imply \eqref{k:split-cobar}: one needs to exclude the diagonal terms
in the coproduct of $C$.
\end{example}

\section{Free \texorpdfstring{$E_\infty$}{E-infinity}-algebras and products of infinite loop spaces}
\label{sec:topological-comparison}\label{sec:topological}

In this section, we relate free $\cE$-algebras to free $E_\infty$-spaces
and deduce Corollary~\ref{main:corollary} from Theorem~\ref{main:poly}; we also prove a localization theorem for symmetric homology (Proposition~\ref{prop:localization}).
Write $\DTop(r):=E_\bullet\Sigma_r$ for the Barratt--Eccles operad in
simplicial sets, so that $\DTop=\Nv\cD$ and $\DMod=k[\DTop]$ in the
notation of Section~\ref{a:section}, and $\cE=C_\bullet(\DTop;k)$ is its
normalized chain operad.  Thus
\[
 \E(V)=\bigoplus_{r\geq 0}
       \cE(r)\otimes_{k[\Sigma_r]}V^{\otimes r}.
\]
The shuffle maps make the normalized chains on a simplicial
$\DTop$-algebra an $\cE$-algebra.

There are two free-space constructions to distinguish.  For an unbased
simplicial set $Y$, put
\[
 \mathcal D_+Y=
 \coprod_{r\geq 0}\DTop(r)\times_{\Sigma_r}Y^r.
\]
For a based simplicial set $X$, let $\mathcal D_*X$ be the quotient of
$\mathcal D_+X$ in which a label equal to the basepoint is deleted, using the
nullary operation of $\DTop$.  In particular, the basepoint of $X$ maps
to the unit of $\mathcal D_*X$.  This is the based free-algebra construction
of \cite[Construction~2.4]{May}.

Let $F_r\mathcal D_*X$ consist of configurations with at most $r$ labels, so
that $F_0\mathcal D_*X=\{1\}$.  If $\Phi_rX\subset X^r$ denotes the fat
wedge, the
defining quotient gives a pushout
\[
\begin{CD}
 \DTop(r)\times_{\Sigma_r}\Phi_rX @>>>
             \DTop(r)\times_{\Sigma_r}X^r\\
 @VVV @VVV\\
 F_{r-1}\mathcal D_*X @>>> F_r\mathcal D_*X.
\end{CD}
\]
Consequently, for $r\geq 1$,
\begin{equation}
 \label{eq:free-space-layer}
 F_r\mathcal D_*X/F_{r-1}\mathcal D_*X
 \cong
 \DTop(r)_+\wedge_{\Sigma_r}X^{\wedge r}.
\end{equation}
In simplicial sets the maps along the upper row are monomorphisms.  This
also gives the usual filtration by cofibrations after realization; compare
\cite[Proposition~2.6]{May}.

\begin{proposition}
\label{prop:free-chains-sphere-product}
Let $d_1,\ldots,d_s$ be nonnegative integers and put
$V=\bigoplus_{j=1}^s k[d_j]$, with zero differential.  Choose an orientation
of each sphere.  There is a quasi-isomorphism of $\cE$-algebras
\begin{equation}
 \label{eq:free-chains-sphere-product}
 \E(V)\longrightarrow
 C_\bullet\!\left(\prod_{j=1}^s\mathcal D_*S^{d_j};k\right),
\end{equation}
where the right-hand side may be computed using simplicial models of the
spheres.  These maps can be chosen over $\mathbb Z$ and commute with change
of coefficients.
\end{proposition}

\begin{proof}
We use the simplicial spheres $K_d=\Delta[d]/\partial\Delta[d]$ for
$d>0$, and let $K_0$ be the pointed two-element set.  Let
$u_d\in C_d(\mathcal D_*K_d;k)$ denote the image of the nondegenerate
$d$-simplex of $K_d$ (for $d=0$, of the nonbasepoint vertex) under the
canonical map $K_d\to\mathcal D_*K_d$; this is a cycle representing the
chosen orientation.

We first treat a single sphere.  The assignment of the generator of
$k[d]$ to $u_d$ extends uniquely to a morphism of $\cE$-algebras
\[
 \phi_d:\E(k[d])\longrightarrow C_\bullet(\mathcal D_*K_d;k).
\]
Filter the source by arity at most $r$ and the target by
$C_\bullet(F_r\mathcal D_*K_d;k)$.  The map $\phi_d$ preserves these
filtrations.  By \eqref{eq:free-space-layer}, the $r$th target quotient is
\[
 C_\bullet\bigl(
 \DTop(r)\times_{\Sigma_r}K_d^r,
 \DTop(r)\times_{\Sigma_r}\Phi_rK_d;k\bigr).
\]
On this quotient the map induced by $\phi_d$ is the relative shuffle map
\begin{equation}
 \label{eq:relative-sphere-shuffle}
 \cE(r)\otimes_{k[\Sigma_r]}k[d]^{\otimes r}
 \longrightarrow
 C_\bullet\bigl(
 \DTop(r)\times_{\Sigma_r}K_d^r,
 \DTop(r)\times_{\Sigma_r}\Phi_rK_d;k\bigr).
\end{equation}
This is a quasi-isomorphism: indeed, the reduced normalized chains
of $K_d$ are $k[d]$, and the Eilenberg--Zilber (shuffle) map identifies
$\cE(r)\otimes k[d]^{\otimes r}$ with the relative chains of the pair
$\DTop(r)\times(K_d^r,\Phi_rK_d)$ up to a $\Sigma_r$-equivariant
quasi-isomorphism, where $\Sigma_r$ acts on $k[d]^{\otimes r}$ with Koszul
signs.  Since both complexes consist of free $k[\Sigma_r]$-modules, this
quasi-isomorphism is preserved by passing to $\Sigma_r$-coinvariants.

Since $\phi_d$ is the identity in filtration zero, it follows by
induction on $r$ (using the short exact sequences associated to the two
filtrations) that $\phi_d$ is a quasi-isomorphism on every finite stage,
and hence on the filtered union.

For several spheres, put
$Z=\prod_{j=1}^s\mathcal D_*K_{d_j}$, with its componentwise
$\DTop$-action.  The inclusion of the $j$th factor, with all other
coordinates equal to the unit, gives a cycle $u_j\in C_{d_j}(Z;k)$.
These cycles define a morphism
\[
 \phi:\E(V)\longrightarrow C_\bullet(Z;k).
\]
Filter $Z$ by
\[
 F_rZ=
 \bigcup_{r_1+\cdots+r_s\leq r}
 \prod_{j=1}^s F_{r_j}\mathcal D_*K_{d_j}.
\]
The map $\phi$ is filtered.  For a tuple
$\boldsymbol r=(r_1,\ldots,r_s)$ of total size $r$, set
$G_{\boldsymbol r}=\prod_j\Sigma_{r_j}$ and
$L_{\boldsymbol r}=\bigotimes_j k[d_j]^{\otimes r_j}$.
The corresponding summand of the source quotient is
\[
 \operatorname{Res}^{\Sigma_r}_{G_{\boldsymbol r}}\cE(r)
       \otimes_{k[G_{\boldsymbol r}]}L_{\boldsymbol r}.
\]
By the product version of \eqref{eq:relative-sphere-shuffle}, the
corresponding target quotient is quasi-isomorphic to
\[
 C_\bullet\!\left(\prod_j E_\bullet\Sigma_{r_j};k\right)
       \otimes_{k[G_{\boldsymbol r}]}L_{\boldsymbol r}.
\]
On these quotients $\phi$ is induced by deleting, in the $j$th coordinate,
the inputs belonging to the other factors.  The resulting
$G_{\boldsymbol r}$-equivariant map
\[
 E_\bullet\Sigma_r\longrightarrow
       \prod_j E_\bullet\Sigma_{r_j}
\]
is a map between contractible free $G_{\boldsymbol r}$-simplicial sets;
hence it induces a chain homotopy equivalence between free resolutions of
the trivial $k[G_{\boldsymbol r}]$-module, which is preserved by tensoring
with $L_{\boldsymbol r}$.  Thus $\phi$ is a quasi-isomorphism on every
filtration quotient, and \eqref{eq:free-chains-sphere-product} follows by
induction as above.  Since all constructions are defined over $\Z$, they
commute with change of coefficients.
\end{proof}

\begin{corollary}
\label{cor:free-chains-stable-spheres}
Let $s_d$ be nonnegative integers, only finitely many of which are nonzero,
and put $V=\bigoplus_{d\geq 0}k[d]^{\oplus s_d}$.  There is an equivalence
of $E_\infty$-algebras over $k$
\begin{equation}
 \label{eq:free-chains-stable-spheres}
 \E(V)\simeq
 C_\bullet\!\left(
 C_\infty(S^0)^{s_0}\times
 \prod_{d\geq 1}(QS^d)^{s_d};k\right),
 \qquad QX=\Omega^\infty\Sigma^\infty X.
\end{equation}
$($Here, to compare algebras over different $E_\infty$-operads, we restrict them to a common $E_\infty$-operad, e.g.\ to the product of the two.$)$  In particular,
\eqref{eq:free-chains-stable-spheres} induces an isomorphism of graded
commutative algebras, compatible with Dyer--Lashof operations when
$k=\mathbb F_p$.
\end{corollary}

\begin{proof}
For $d>0$, the sphere $S^d$ is connected, and the comparison of
$E_\infty$-operads together with the approximation theorem gives
\[
 \mathcal D_*S^d\simeq C_\infty(S^d)\simeq QS^d
\]
(see \cite[Propositions~3.4 and~3.10, Theorem~2.7, and
Corollary~6.3]{May}), compatibly with the operad actions restricted to a
common operad.  For $d=0$, we have
\[
 \mathcal D_*S^0=
 \coprod_{r\geq 0}E_\bullet\Sigma_r/\Sigma_r
 \simeq
 \coprod_{r\geq 0}C_\infty(r)/\Sigma_r
 =C_\infty(S^0)\,,
\]
where the middle equivalence is given componentwise by the two
projections from $(E\Sigma_r\times C_\infty(r))/\Sigma_r$.  The corollary
now follows from Proposition~\ref{prop:free-chains-sphere-product} by
applying normalized chains.
\end{proof}

\subsection{Proof of Corollary~\ref{main:corollary}}

Let $A=k[x_1,\ldots,x_n]$ and $V=k^n$.  Since $A$ is free as a $k$-module,
Theorem~\ref{main:A}, Theorem~\ref{main:B}, and
Corollary~\ref{k:polynomial-splitting} give a zigzag of quasi-isomorphisms
of $E_\infty$-algebras
\begin{equation}\label{eq:polynomial-chain-model}
 N\HS(A)\,\simeq\,B(\D,T,A)\,\simeq\,\Linf(A)
 \,\simeq\,\E\Bigl(\,\bigoplus_{i=1}^n\wedge^iV[i-1]\Bigr).
\end{equation}
The last $\cE$-algebra has $\binom ni$ free generators of degree $i-1$ for
each $i=1,\ldots,n$.  Applying
Corollary~\ref{cor:free-chains-stable-spheres} with $s_{i-1}=\binom ni$
and taking homology, we get the isomorphism \eqref{eq:AF-polynomial} of
graded commutative algebras, where the right-hand side is equipped with
the Pontryagin product.  Since every comparison in
\eqref{eq:polynomial-chain-model} and in
Corollary~\ref{cor:free-chains-stable-spheres} preserves the
$E_\infty$-structures, this isomorphism also preserves the Dyer--Lashof
operations when $k=\mathbb F_p$.  \qed

\begin{remark}\label{rem:multigrading}
All quasi-isomorphisms in \eqref{eq:polynomial-chain-model} preserve the
$\N^n$-grading, where the generator indexed by a subset $I$ is given
weight $\mathbf1_I$.  Thus, the isomorphism \eqref{eq:AF-polynomial}
transfers the monomial grading of $\HS_*(k[x_1,\ldots,x_n])$ to the
homology of the product of spaces on the right.  Note that, for the
factors corresponding to the spheres of positive dimension, this is a
grading on homology determined by the chosen generators; it does not come
from a decomposition of the space into components.
\end{remark}

\begin{remark}\label{rem:characteristic-zero}
If $k$ is a field of characteristic zero, the natural map from the free
$\cE$-algebra to the free graded commutative algebra is a
quasi-isomorphism, and \eqref{eq:polynomial-chain-model} gives
\[
 \HS_*(k[x_1,\ldots,x_n])\cong
 \Sym\Bigl(\,\bigoplus_{i=1}^n\wedge^iV[i-1]\Bigr),
\]
which is the result of \cite[Theorem~1.2]{BR23}.  Over an arbitrary ring,
the coinvariants of symmetric groups are not exact; the argument of
Section~\ref{sec:koszul} avoids this problem by using only the free orbits
that occur in the squarefree multidegrees of the attaching cycles.
\end{remark}

\begin{remark}\label{rem:wedge}
The proof of Proposition~\ref{prop:free-chains-sphere-product} for a
single sphere applies verbatim to the wedge
$K=\bigvee_{j=1}^sK_{d_j}$, whose reduced normalized chain complex is
$V=\bigoplus_jk[d_j]$ with zero differential: it shows that the natural
map $\E(V)\to C_\bullet(\mathcal D_*K;k)$ is a quasi-isomorphism of
$\cE$-algebras.  Moreover, by the same filtration argument, the comparison
between the monads $\mathcal D_*$ and $C_\infty$ induces an isomorphism on
homology for any based simplicial set.  Hence, the isomorphism
\eqref{eq:AF-polynomial} can be rewritten in the form
\begin{equation}
\label{eq:c_inf}
 \HS_*(k[x_1,\ldots,x_n])\cong H_*(C_\infty(X_n);k)\,,
% \qquad  X_n:=\bigvee_{\varnothing\ne I\subseteq\{1,\ldots,n\}}S^{|I|-1}.
\end{equation}
where $\,X_n:=\bigvee_{\varnothing \not= I\subseteq\{1,\ldots,n\}}S^{|I|-1}\,$.
\end{remark}
\subsection{Localization and Laurent polynomials}
\label{sec:localization}
We conclude this section with another application of Theorem~\ref{main:B}.

\begin{proposition}
\label{prop:localization}
Let $A$ be a $k$-flat associative algebra, and let $S$ be a central multiplicative subset. Then
\[ \HS_*(A)[\bar{S}^{-1}] \,\cong\, \HS_*(A[S^{-1}])\,,\]
naturally as graded algebras, where $\bar{S}$ denotes the image of $S$ in $\HS_0(A)$.
\end{proposition}
\begin{proof}
By \cite[Theorem 3.10, Theorem 5.3]{BCL}, $A[S^{-1}] \simeq k\langle S,S^{-1}\rangle \coprod^h_{k\langle S \rangle} A$, where $k\langle S\rangle$ is the free $k$-algebra generated by $S$. Hence, 
\begin{equation}\label{eq:einfpushout}
\Linf(A[S^{-1}]) \simeq \Linf(k\langle S,S^{-1}\rangle) \coprod^h_{\Linf(k\langle S\rangle)} \Linf(A) \simeq F[e_s^{-1} :s \in S] \otimes^{\mathbb{L}}_{F} \Linf(A)\,.
\end{equation}
Here, $F:=\E(k^S)$ stands for the free $\cE$-algebra generated by the free $k$-module $k^S$ on the underlying set $S$, and $F[e_s^{-1} : s \in S]$ stands for its localization with respect to the image of $S$ in $H_0(F)$. Indeed, by \cite[Lemma 3.9]{BCL}, and the change of operads adjunction, maps from $\Linf(k\langle S,S^{-1}\rangle)$ to an $\cE$-algebra $B$ correspond to maps of $\cE$-algebras from $F$ to $B$ that carry each $e_s$ to a unit in $H_0(B)$. Hence the last homotopy pushout displayed in \eqref{eq:einfpushout} is the $E_{\infty}$-localization of $\Linf(A)$ at $\bar{S}$. Since the localization of an $E_{\infty}$-algebra at degree $0$-classes localizes its homology, we have
\[  H_*(\Linf(A))[\bar{S}^{-1}]\,\cong\, H_\ast[\Linf(A[S^{-1}])] .
\]
Since $A$ is $k$-flat, so is $A[S^{-1}]$. The desired proposition then follows from Theorem \ref{main:B}.   
\end{proof}

Note that the $n$-torus $\mathbb T^n=B\Z^n$ is stably equivalent to the
suspension of $X_n$: indeed,
$\Sigma\mathbb T^n\simeq\bigvee_{I\ne\varnothing}S^{|I|+1}
=\Sigma^2X_n$.  Hence, by Fiedorowicz's theorem
\cite[Theorem~2]{Au1}, the symmetric homology of the algebra of Laurent polynomials is given by ({\it cf.} \cite[Corollary~1]{AF07})
\[
 \HS_*(k[x_1^{\pm1},\ldots,x_n^{\pm1}])\cong
 H_*(\Omega\,\Omega^\infty\Sigma^\infty(\mathbb T^n);k)\cong
 H_*(\Omega^\infty\Sigma^\infty(X_n);k)\,.
\] 
As a consequence of Proposition~\ref{prop:localization}, we get
\begin{corollary}
\label{cor:group_completion}
There is a unique isomorphism of graded algebras
\[ \phi^{\pm}\,:\,\HS_*(k[x_1^{\pm1},\ldots,x_n^{\pm1}]) \,\stackrel{\sim}{\to}\, H_*(QX_n;k)
\]
commuting with localization $l:k[x_1,\ldots,x_n] \to k[x_1^{\pm1},\ldots,x_n^{\pm1}]$
in the sense that
$$
\phi^{\pm} \circ \HS_*(l) = H_*(g) \circ \phi\,, 
$$
where $\phi$ is the isomorphism \eqref{eq:c_inf} and $\,g:\,C_\infty(X_n) \to QX_n$ the group completion map.
\end{corollary}

\begin{proof}
Indeed, each $x_i$ is identified by \eqref{eq:c_inf} with the component class of the $i$-th $S^0$ generator of $X_n$. It follows from Proposition \ref{prop:localization} that the localization map on symmetric homologies and the group completion map $H_*(C_\infty(X_n);k) \to H_*(QX_n;k)$ localize at the same classes (by the group completion theorem, the latter map is the localization of the Pontryagin ring $H_*(C_\infty(X_n);k)$ at the classes of $\pi_0[C_\infty(X_n)]\cong\N^n$). This proves the desired corollary.
\end{proof}

\section{Animated symmetric homology}
\label{sec:animated}

In this section, using the animation formalism of \cite{CS24}, we define animated symmetric homology and relate it to topological symmetric homology introduced in
\cite{AKMP} and \cite{ACGGM}.  The main results of this section are
Theorem~\ref{an:comparison}, which is Proposition~\ref{main:C0} of the
Introduction, and Corollary~\ref{an:sifted-extension}, which is part $(a)$
of Theorem~\ref{main:C}; part $(b)$ of that theorem will be proved in
Section~\ref{sec:comparisons}.
We begin by recalling the definition of topological symmetric homology.

\subsection{Topological symmetric homology}

Let $\mathcal V$ be a presentable symmetric monoidal $\infty$-category
whose tensor product preserves colimits separately in each variable.  By
\cite[Proposition~3.10]{AKMP} (see also \cite[Section~2.2]{ACGGM}), the
category $\dS_+$, with ordered disjoint union, is equivalent to the
symmetric monoidal envelope of the associative $\infty$-operad.  Hence,
any $E_1$-algebra $R$ in $\mathcal V$ determines a symmetric monoidal
functor
\[
 B_{\mathrm{sym},+}R:\dS_+\longrightarrow\mathcal V,
 \qquad \underline r\longmapsto R^{\otimes r},
\]
which is a homotopy coherent version of the (extended) symmetric bar
construction.  The colimit of this functor carries a canonical structure
of a commutative algebra in $\mathcal V$, and by
\cite[Theorem~3.2.1]{ACGGM}, applied to the map of $\infty$-operads
$f:\mathsf{Assoc}\to\mathsf{Comm}$, there is a natural equivalence of
commutative algebras
\begin{equation}\label{an:ACGGM-general}
 \operatorname*{colim}_{\dS_+} B_{\mathrm{sym},+}R\,\simeq\,f_!R,
\end{equation}
where $f_!$ is the left adjoint of the restriction functor
$\operatorname{CAlg}(\mathcal V)\to\operatorname{Alg}_{E_1}(\mathcal V)$.
Moreover, the inclusion $\dS\hookrightarrow\dS_+$ is cofinal (see
\cite[Lemma~2.2.4]{ACGGM}), so that the colimit in
\eqref{an:ACGGM-general} may be computed over $\dS$.

For $\mathcal V=\mathrm{Sp}$, the colimit in \eqref{an:ACGGM-general} is,
by definition, the topological symmetric homology $\TS(R)$ of the
$E_1$-ring spectrum $R$, and \eqref{an:ACGGM-general} is the equivalence
of \cite[Corollary~3.2.3]{ACGGM}.  More generally, for a commutative ring
spectrum $K$ and $\mathcal V=\Mod_K$, we get the relative theory
\begin{equation}\label{an:relative-topological-definition}
 \TS(R/K):=
 \operatorname*{colim}_{[n]\in\dS}\,R^{\otimes_K(n+1)},
 \qquad R\in\operatorname{Alg}_{E_1}(\Mod_K),
\end{equation}
which is a special case of the relative topological $\Delta G$-homology
defined in \cite[Definition~5.1.2]{ACGGM}.

\subsection{{Animation}}
We review the categorical formalism of animation developed 
by K. \v{C}esnavi\v{c}ius and P. Scholze in \cite[Section~5.1]{CS24} (a brief exposition can be found in Chapter 7 of \cite{Khan}). 

A category $\mathcal C$ is called
\emph{algebraic} if there is an essentially small full subcategory
$\mathcal F_{\mathcal C}\subset\mathcal C$, closed under finite
coproducts, such that the restricted Yoneda functor yields an equivalence:
\begin{equation}\label{an:algebraic-category}
 \mathcal C\,\xrightarrow{\sim}\,
 \operatorname{Fun}_{\Pi}(\mathcal F_{\mathcal C}^{\mathrm{op}},\mathrm{Set})\,,
 \qquad
 X \,\mapsto\,\operatorname{Hom}_{\mathcal C}(\,\text{--}\,,X)\,,
\end{equation}
where $\operatorname{Fun}_{\Pi}  $ denotes the category of functors 
preserving finite products.  The category $\mathcal F_{\mathcal C}$ is spanned by
compact projective objects $P$ in $\mathcal C$ (so that the corresponding functors
$\operatorname{Hom}_{\mathcal C}(P,\,\text{--}\,)$ commute with filtered colimits and
reflexive coequalizers called \emph{$1$-sifted colimits} in \cite{CS24}).
In fact, one can always take $\mathcal F_{\mathcal C}$ to be the full
subcategory $\mathcal C^{\mathrm{sfp}}$ consisting of {\it all} compact projective objects
of $\mathcal C$, but it is often convenient to use smaller subcategories.
An algebraic category $\mathcal C$ is the free completion of
$\mathcal F_{\mathcal C}$ under $1$-sifted colimits: a functor on
$\mathcal C$ that preserves such colimits is determined by its restriction
to $\mathcal F_{\mathcal C}$ (see \cite[5.1.1]{CS24}).

{The \emph{animation} of an algebraic category
$\mathcal C$ is the $\infty$-category
\begin{equation}\label{an:animation-definition}
 \Ani(\mathcal C):=
 \operatorname{Fun}_{\Pi}(\mathcal F_{\mathcal C}^{\mathrm{op}},\mathcal{S})\,,
\end{equation}
where $\mathcal{S}$ is the $\infty$-category of spaces
(or, equivalently, $\infty$-groupoids).  Up to equivalence, it does not
depend on the choice of $\mathcal F_{\mathcal C}$, and it is characterized
by the following universal property: for any $\infty$-category
$\mathcal V$ with sifted colimits, restriction along the Yoneda embedding
$\mathcal F_{\mathcal C}\hookrightarrow\Ani(\mathcal C)$ gives an
equivalence
\begin{equation}\label{an:animation-universal-property}
 \operatorname{Fun}_{\Sigma}(\Ani(\mathcal C),\mathcal V)
 \xrightarrow{\ \sim\ }
 \operatorname{Fun}(\mathcal F_{\mathcal C},\mathcal V)\,,
\end{equation}
where $\operatorname{Fun}_{\Sigma}$ denotes the functors preserving sifted
colimits, i.e.\ filtered colimits and geometric realizations (see
\cite[Proposition~5.5.8.15]{HTT} and \cite[Section~5.1.4]{CS24}).  The category $\mathcal C$ is identified with the
full subcategory of discrete ($0$-truncated) objects of
$\Ani(\mathcal C)$, i.e.\ the functors in \eqref{an:animation-definition}
with values in $\mathrm{Set}\subset\mathcal{S}$, and the inclusion
$\mathcal C\hookrightarrow\Ani(\mathcal C)$ has a left adjoint $\pi_0$.

{If the category $\mathcal C$ is additive, every
functor in \eqref{an:animation-definition} lifts canonically to connective
spectra, and the inclusion
$\mathrm{Sp}_{\geq0}\hookrightarrow\mathrm{Sp}$ of connective spectra
into all spectra induces a fully faithful embedding
\begin{equation}\label{an:derived-category}
 \Ani(\mathcal C)\,\simeq\,
 \operatorname{Fun}_{\Pi}(\mathcal F_{\mathcal C}^{\mathrm{op}},\mathrm{Sp}_{\geq0})
 \,\hookrightarrow\,
 \operatorname{Fun}_{\Pi}(\mathcal F_{\mathcal C}^{\mathrm{op}},\mathrm{Sp})
 =:D(\mathcal C)
\end{equation}
(see \cite[Proposition C.1.5.7 and Remark C.1.5.9]{SAG}).  The $\infty$-category
$D(\mathcal C)$ is stable \cite[Lemma~2.61]{Pst}; it is called the \emph{derived
$\infty$-category} of $\mathcal C$.  We
write $D(\mathcal C)_{\geq0} \simeq \Ani(\mathcal C) $ for the essential image of the embedding \eqref{an:derived-category}, and refer to it as a non-abelian derived category of $\mathcal C$ ({\it cf.} \cite[Section 5.5.8]{HTT}).}

{The following examples are important for us.  First,
the category $\Mod_k$ is algebraic and additive, with
$\mathcal F_{\mathcal C}=\mathcal F_k$ being the category of finitely
generated free $k$-modules.  Its animation is the $\infty$-category
\[
 \cM:=\Ani(\Mod_k)\,\simeq\,
 \operatorname{Fun}_{\Pi}(\mathcal F_k^{\mathrm{op}},\mathrm{Sp}_{\geq0})
 \,=\,D(k)_{\geq0}
\]
of connective complexes of $k$-modules, and
\eqref{an:derived-category} is the natural inclusion
$D(k)_{\geq0}\hookrightarrow D(k)$ into the derived $\infty$-category of
$k$ (see \cite[Section~5.1.7]{CS24}).  We equip $\cM$ with the derived
tensor product over $k$.  Second, the category $\Alg_k$ is algebraic, with
$\mathcal F_{\mathcal C}=\mathrm{FreeAss}_k$ being the full subcategory of
finitely generated free algebras $T(k^r)$, $r\geq0$.  Its animation is the
$\infty$-category of animated associative $k$-algebras:
\begin{equation}\label{an:models}
 \mathrm{AAlg}_k
 :=\Ani(\Alg_k)=
 \operatorname{Fun}_{\Pi}(\mathrm{FreeAss}_k^{\mathrm{op}},\mathcal{S})
 \,\simeq\,s\Alg_k[W^{-1}]
 \,\simeq\,\operatorname{Alg}_{E_1}(\cM)\,,
\end{equation}
where $W$ is the class of weak equivalences of simplicial algebras.  The
last equivalence in \eqref{an:models} is
\cite[Proposition~7.1.4.18]{HA}.  In this case, the universal property
\eqref{an:animation-universal-property} reads
\begin{equation}\label{an:sifted-universal-property}
 \operatorname{Fun}_{\Sigma}(\mathrm{AAlg}_k,\mathcal V)
 \xrightarrow{\ \sim\ }\operatorname{Fun}(\mathrm{FreeAss}_k,\mathcal V)\,.
\end{equation}
In particular, natural transformations between functors on
$\mathrm{AAlg}_k$ that preserve sifted colimits are determined by their
restrictions to $\mathrm{FreeAss}_k$.  Finally, the category
$\mathrm{CAlg}_k$ of commutative $k$-algebras is algebraic, with
$\mathcal F_{\mathcal C}=\mathrm{Poly}_k$ being the category of finitely
generated polynomial algebras; its
animation $\mathrm{ACAlg}_k:=\Ani(\mathrm{CAlg}_k)$ is the
$\infty$-category of animated commutative $k$-algebras, which will be
used in Section~\ref{sec:representation}.}

{Now, let $F:\mathcal C\to\mathcal D$ be a functor
between algebraic categories that preserves filtered colimits and
reflexive coequalizers.  The \emph{animation} of $F$ is the unique functor
$\Ani(F):\Ani(\mathcal C)\to\Ani(\mathcal D)$ that preserves sifted
colimits and restricts to $F$ on $\mathcal F_{\mathcal C}$ (see
\cite[Section~5.1.4]{CS24}).  Following \cite[Section 5.5.8]{HTT},
we call $\Ani(F)$ the (left) \emph{derived functor} of $F$ and write
\begin{equation}\label{an:LF-notation}
 \bL F:=\Ani(F)\,.
\end{equation}
This notation is consistent with the one we used earlier: for example,
the derived tensor product on $\cM$ is the animation of the tensor product
on $\Mod_k$, and the forgetful functor $U:\mathrm{AAlg}_k\to\cM$ is the
animation of the forgetful functor $\Alg_k\to\Mod_k$.  More generally, if
$\mathcal C$ and $\mathcal D$ are additive and $F$ is an additive functor,
then $\bL F$ is the restriction to $D(\mathcal C)_{\geq0}$ of the
classical (total) left derived functor of $F$.  The functor $\bL F$
satisfies $\pi_0\circ\bL F\cong F\circ\pi_0$; in particular, for every
$X\in\mathcal C$, there is a canonical map
\begin{equation}\label{an:truncation-map}
 \bL F(X)\longrightarrow\pi_0[\bL F(X)]\cong F(X)\,.
\end{equation}
In general, animation is not compatible with composition: for functors
$F:\mathcal C\to\mathcal D$ and $G:\mathcal D\to\mathcal E$ as above, there
is only a natural transformation
\begin{equation}\label{an:composition}
 \bL G\circ\bL F\longrightarrow\bL(G\circ F)\,,
\end{equation}
which is an equivalence if, for every $P\in\mathcal F_{\mathcal C}$, the
object $F(P)$ is a filtered colimit of objects of
$\mathcal F_{\mathcal D}$, or if $\bL G$ takes the objects $F(P)$,
$P\in\mathcal F_{\mathcal C}$, to discrete objects of $\Ani(\mathcal E)$
(see \cite[Proposition~5.1.5]{CS24}).  We will need one more example of an
algebraic category.}

\begin{lemma}\label{an:diagram-animation}
{Let $I$ be a small category, and let $\mathcal F_I$ be
the full subcategory of $\operatorname{Fun}(I,\Mod_k)$ spanned by finite
direct sums of the functors
$P_i:=k[\operatorname{Hom}_I(i,\,\text{--}\,)]$, $i\in I$.}
\begin{enumerate}
\item[$(a)$] {The category
$\operatorname{Fun}(I,\Mod_k)$ is algebraic and additive, with
$\mathcal F_{\mathcal C}=\mathcal F_I$.}
\item[$(b)$] {There is a natural equivalence of
$\infty$-categories
\[
 \Ani[\operatorname{Fun}(I,\Mod_k)]\,=\,
 \operatorname{Fun}_{\Pi}(\mathcal F_I^{\mathrm{op}},\mathcal{S})
 \,\simeq\,\operatorname{Fun}(I,\cM)
\]
that restricts to the canonical inclusion on
$\operatorname{Fun}(I,\Mod_k)$.}
\item[$(c)$] {Under the equivalence of $(b)$, the
derived functor of the colimit functor on
$\operatorname{Fun}(I,\Mod_k)$ is the colimit functor on
$\operatorname{Fun}(I,\cM)$, i.e.\ the homotopy colimit:
$\bL\operatorname{colim}_I\simeq\hocolim_I$.  In particular, for any
$M\in\operatorname{Fun}(I,\Mod_k)$, we have
$H_*[\bL\operatorname{colim}_I(M)]\cong\Tor_*^I(k,M)$.}
\end{enumerate}
\end{lemma}

\begin{proof}
{$(a)$ By the Yoneda Lemma,
$\operatorname{Hom}(P_i,M)\cong M(i)$ for any
$M\in\operatorname{Fun}(I,\Mod_k)$.  Since colimits of $I$-diagrams are
computed objectwise, the functors $\operatorname{Hom}(P_i,\,\text{--}\,)$
commute with filtered colimits and reflexive coequalizers; hence the
objects of $\mathcal F_I$ are compact projective.  On the other hand,
every $I$-diagram of $k$-modules is the cokernel of a map between direct
sums of the diagrams $P_i$; hence the objects of $\mathcal F_I$ generate
$\operatorname{Fun}(I,\Mod_k)$ under colimits.  It follows that the
restricted Yoneda functor \eqref{an:algebraic-category} is an equivalence
for $\mathcal F_{\mathcal C}=\mathcal F_I$ (see
\cite[Section~5.1.1]{CS24}; {\it cf.}~\cite[Example~7.1.6]{Khan}}).

{$(b)$ By \cite[Corollary~5.5.9.3]{HTT} (see also
\cite[Section~5.1.4]{CS24}), the $\infty$-category
\eqref{an:animation-definition} is the one underlying the model category
of simplicial objects in $\mathcal C$, in which a map $f$ is a weak
equivalence (resp., fibration) if and only if
$\operatorname{Hom}_{\mathcal C}(P,f)$ is a weak equivalence (resp.,
fibration) of simplicial sets for every $P\in\mathcal F_{\mathcal C}$.
For $\mathcal C=\operatorname{Fun}(I,\Mod_k)$, a simplicial object in
$\mathcal C$ is an $I$-diagram of simplicial $k$-modules, and, by $(a)$,
the weak equivalences and fibrations of such diagrams are detected
objectwise.  Thus, we get the projective model structure on the category
$\operatorname{Fun}(I,s\Mod_k)$.  By \cite[Proposition~4.2.4.4]{HTT}, the
$\infty$-category underlying this model category is equivalent to the
$\infty$-category of functors from (the nerve of) $I$ to the
$\infty$-category underlying $s\Mod_k$, which is $\cM$ by the Dold--Kan
correspondence.}

{$(c)$ The colimit functor
$\operatorname{Fun}(I,\cM)\to\cM$ preserves all colimits, and it commutes
with $\pi_0$, since $\pi_0:\cM\to\Mod_k$ is a left adjoint.  Moreover, it
takes each $P_i$ to a discrete object: indeed, $P_i$ is the left Kan
extension of $k$ along the inclusion $\{i\}\hookrightarrow I$, so that
$\hocolim_IP_i\simeq k$.  Hence, for every $P\in\mathcal F_I$, the
canonical map
$\hocolim_IP\to\pi_0[\hocolim_IP]\cong\operatorname{colim}_IP$ is an
equivalence, and the first claim follows from the universal property
\eqref{an:animation-universal-property}.  The last claim holds because
$\Tor_*^I(k,\,\text{--}\,)$ are the classical left derived functors of
$\operatorname{colim}_I$.}
\end{proof}

We will use the following standard dictionary between chain models and
$\infty$-categories.  By the rectification theorem \cite[Theorem 4.1.1]{Hin}
(restricted to connective objects)\footnote{Indeed, the operad $\cE$ (resp., the associative operad) is admissible and $\Sigma$-cofibrant (i.e., homotopically sound). Further, Hinich's comparison respects the underlying object of $D(k)$, hence restricts to algebras whose underlying complex has vanishing negative homologies.}, the model category of $\cE$-algebras
(resp., associative DG algebras) in non-negatively graded chain complexes
presents the $\infty$-category $\operatorname{CAlg}(\cM)$ (resp.,
$\operatorname{Alg}_{E_1}(\cM)$). Under these equivalences, the left
Quillen functor $\cE\circ_{\As}(\,\text{--}\,)$ of
Section~\ref{sec:derived} presents the left adjoint
\[
 \Linf:\mathrm{AAlg}_k\longrightarrow\operatorname{CAlg}(\cM)
\]
of the forgetful functor; thus, our notation is consistent with that of
Section~\ref{sec:derived}.  Furthermore, the normalization functor takes
simplicial $\DMod$-algebras to $\cE$-algebras, and the geometric
realization of a simplicial object in $\operatorname{CAlg}(\cM)$
represented by a bisimplicial $\DMod$-algebra is represented by its
diagonal: this follows from the fact that the forgetful functor
$\operatorname{CAlg}(\cM)\to\cM$ preserves and detects sifted colimits
\cite[Corollary~3.2.3.2]{HA}.

\subsection{Animated symmetric homology}

For $A\in\mathrm{AAlg}_k$, consider the derived symmetric bar construction
\begin{equation}\label{an:tensor-bar}
 B_{\mathrm{sym},+}^{\bL}A:\dS_+\longrightarrow\cM,
 \qquad
 \underline r\longmapsto A^{\otimes_k^{\bL}r},
\end{equation}
i.e.\ the symmetric monoidal functor associated to $A$, regarded as an
$E_1$-algebra in $\cM$.  We define the \emph{animated symmetric homology}
of $A$ by
\begin{equation}\label{an:SH-definition}
 \HSan(A):=
 \operatorname*{colim}_{\dS_+}
            B_{\mathrm{sym},+}^{\bL}A,
 \qquad
 \HSan_*(A):=
 \pi_*[\HSan(A)].
\end{equation}
By the results of \cite{ACGGM} recalled above, $\HSan(A)$ is a commutative
algebra in $\cM$, which may also be computed as the colimit over $\dS$ of
the diagram $[n]\mapsto A^{\otimes_k^{\bL}(n+1)}$.  Since the inclusion
$\cM\hookrightarrow D(k)$ is symmetric monoidal and preserves colimits,
the symmetric monoidal equivalence $D(k)\simeq\Mod_{Hk}$ of
\cite[Theorem~7.1.2.13]{HA} gives a natural equivalence of
$E_\infty$-algebras
\begin{equation}\label{an:spectral-relative-comparison}
 \HSan(A)\,\simeq\,\TS(HA/Hk),
\end{equation}
where $HA$ denotes the connective $Hk$-algebra corresponding to $A$.
(For a discrete algebra $A$, this is its Eilenberg--Mac~Lane spectrum.)
Thus, the animated symmetric homology is the algebraic form of the
relative topological symmetric homology of connective $Hk$-algebras.

{Next, we show that the derived symmetric bar construction
\eqref{an:tensor-bar} is the animation of the classical one in the sense
of \cite{CS24}.  To this end, we regard the symmetric bar construction as
a functor
\[
 B_{\mathrm{sym},+}:\Alg_k\longrightarrow
 \operatorname{Fun}(\dS_+,\Mod_k)\,,\qquad
 A\longmapsto B_{\mathrm{sym},+}A\,,
\]
and similarly for
$\Bsym:\Alg_k\to\operatorname{Fun}(\dS,\Mod_k)$.  By
Lemma~\ref{an:diagram-animation}, the targets of these functors are {algebraic categories}.}

\begin{proposition}\label{an:animated-bar}
\begin{enumerate}
\item[$(a)$] {The functor $B_{\mathrm{sym},+}$ preserves
$1$-sifted colimits, and its animation is the derived symmetric bar
construction \eqref{an:tensor-bar}: there is a natural equivalence
\[
 {\bL B_{\mathrm{sym},+}}(A)\,\simeq\,B_{\mathrm{sym},+}^{\bL}A
\]
in $\operatorname{Fun}(\dS_+,\cM)$ for all $A\in\mathrm{AAlg}_k$.
Similarly, ${\bL\Bsym}(A)$ is the $\dS$-diagram
$[n]\mapsto A^{\otimes_k^{\bL}(n+1)}$.}
\item[$(b)$] {For an ordinary algebra $A$, the canonical map
${\bL B_{\mathrm{sym},+}}(A)\to B_{\mathrm{sym},+}A$ of
\eqref{an:truncation-map} is given objectwise by the natural maps
$A^{\otimes_k^{\bL}r}\to A^{\otimes r}$.  It is an equivalence if $A$ is
flat over $k$.}
\item[$(c)$] {There are natural equivalences of functors
$\mathrm{AAlg}_k\to\cM$:
\[
 \HSan\,\simeq\,
 {\bL\operatorname{colim}_{\dS_+}}\circ {\bL B_{\mathrm{sym},+}}
 \,\simeq\,
 {\bL\operatorname{colim}_{\dS}}\circ {\bL\Bsym}\,.
\]}
\end{enumerate}
\end{proposition}

\begin{proof}
{$(a)$ Colimits in $\operatorname{Fun}(\dS_+,\Mod_k)$ are
computed objectwise, the forgetful functor $\Alg_k\to\Mod_k$ preserves
$1$-sifted colimits, and so does the functor $M\mapsto M^{\otimes r}$ on
$\Mod_k$ for each $r\geq0$ (because the tensor product preserves colimits
in each variable and the diagonal of a $1$-sifted category is cofinal).
This proves the first claim.  By the same argument, the functor
$A\mapsto B_{\mathrm{sym},+}^{\bL}A$ from
$\mathrm{AAlg}_k\simeq\operatorname{Alg}_{E_1}(\cM)$ to
$\operatorname{Fun}(\dS_+,\cM)$ preserves sifted colimits: its value at
$\underline r$ is the composite of the forgetful functor
$U:\mathrm{AAlg}_k\to\cM$, which preserves sifted colimits by
\cite[Proposition~3.2.3.1]{HA}, with the derived tensor power
$M\mapsto M^{\otimes_k^{\bL}r}$.  Now, if $F=T(k^m)$ is a finitely
generated free algebra, then $F$ is free as a $k$-module; hence
$F^{\otimes_k^{\bL}r}\simeq F^{\otimes r}$ is discrete for all $r$, and
the functor $B_{\mathrm{sym},+}^{\bL}F$ takes values in the full
subcategory $\Mod_k\subset\cM$ of discrete objects, where it coincides
with $B_{\mathrm{sym},+}F$.  This identification is natural with respect
to all algebra homomorphisms between free algebras.  By the universal
property \eqref{an:sifted-universal-property}, the two functors are
therefore equivalent.  The same argument applies to $\Bsym$.}

{$(b)$ By $(a)$, the map in question is the truncation map
$A^{\otimes_k^{\bL}r}\to\pi_0(A^{\otimes_k^{\bL}r})=A^{\otimes r}$ at
each object $\underline r$.  If $A$ is flat over $k$, the derived tensor
powers of $A$ are discrete.}

{$(c)$ This follows from the definition
\eqref{an:SH-definition}, part $(a)$ and
Lemma~\ref{an:diagram-animation}$(c)$, together with the fact that the
inclusion $\dS\hookrightarrow\dS_+$ is cofinal.}
\end{proof}

{We call the functor ${\bL\Bsym}$ the \emph{animated
symmetric bar construction}.  {Note that both $\Bsym$ and $\bL\Bsym$ are determined by the restriction of the symmetric bar construction to finitely generated free algebras: the former is its unique extension to $\Alg_k$ that preserves filtered colimits and reflexive coequalizers \cite[Proposition~7.1.7]{Khan}, while the latter is its unique extension to $\mathrm{AAlg}_k$ that preserves filtered colimits and geometric realizations.}  By contrast, for an ordinary algebra
$A$, the classical symmetric homology is obtained by animating only the
colimit functor: indeed, by Lemma~\ref{an:diagram-animation}$(c)$ (and
\cite[Theorem~31]{Au1}), the complex $N\HS(A)$ represents
${\bL\operatorname{colim}_{\dS}}(\Bsym A)$.  Applying the homotopy
colimit functor to the map of Proposition~\ref{an:animated-bar}$(b)$, we
get a natural map in $\cM$:
\begin{equation}\label{an:underlying-comparison}
 \HSan(A)\longrightarrow N\HS(A)\,,
\end{equation}
which is an equivalence when $A$ is flat over $k$.}

To compute $\HSan(A)$ explicitly, one can take a simplicial (or DG)
resolution $Q\xrightarrow{\sim}A$ whose underlying module is degreewise
flat over $k$: the ordinary tensor powers $Q^{\otimes r}$ then represent
the derived tensor powers of $A$, and the simplicial replacement of the
diagram $\underline r\mapsto Q^{\otimes r}$, i.e.\ the diagonal of
$\HS(Q)$, represents the underlying complex of $\HSan(A)$.

Next, let $\mathbb T_k$ and $\mathbb D_k$ denote the free associative and
the free $E_\infty$-algebra monads on $\cM$:
\begin{equation}\label{an:derived-monads}
 \mathbb T_k(V)=\bigoplus_{r\geq0}V^{\otimes_k^{\bL}r},
 \qquad
 \mathbb D_k(V)=\bigoplus_{r\geq0}
       \bigl(V^{\otimes_k^{\bL}r}\bigr)_{h\Sigma_r},
\end{equation}
where the subscript $h\Sigma_r$ denotes homotopy orbits.  The map of
operads $\mathsf{Assoc}\to\mathsf{Comm}$ induces a map of monads
$\mathbb T_k\to\mathbb D_k$.  We define the \emph{derived two-sided bar
construction} of $A\in\mathrm{AAlg}_k$ by
\[
 B^{\bL}(\D,T,A):=
 \bigl|\,[p]\longmapsto\mathbb D_k(\mathbb T_k^p\,UA)\,\bigr|,
\]
where $UA\in\cM$ is the underlying module of $A$, and the geometric
realization is taken in $\operatorname{CAlg}(\cM)$.

{Note that the derived two-sided bar construction can also
be obtained by animation.  Indeed, the functor
$A\mapsto B_{\bullet,\bullet}(\D,T,A)$ from $\Alg_k$ to the category
$\operatorname{Fun}(\Delta^{\mathrm{op}}\times\Delta^{\mathrm{op}},\Mod_k)$
of bisimplicial $k$-modules preserves $1$-sifted colimits (by the same
argument as in the proof of Proposition~\ref{an:animated-bar}), and its
animation takes $A\in\mathrm{AAlg}_k$ to the bisimplicial object in $\cM\,$:
$$
(p,q)\,\mapsto\,
\bigoplus_{r\geq0}k[E_q\Sigma_r]\otimes_{k[\Sigma_r]}
(\mathbb T_k^p\,UA)^{\otimes_k^{\bL}r}\,.
$$
The homotopy colimit of this object over
$\Delta^{\mathrm{op}}\times\Delta^{\mathrm{op}}$ represents the underlying
object of $B^{\bL}(\D,T,A)$.}

\begin{theorem}[{{\it cf.} \cite[Theorem~3.2.1]{ACGGM}}]
\label{an:comparison}
For every animated associative $k$-algebra $A$, there are natural
equivalences in $\operatorname{CAlg}(\cM)$:
\begin{equation}\label{an:main-equivalence}
 \HSan(A)\,\simeq\,\Linf(A)\,\simeq\, B^{\bL}(\D,T,A)\,.
\end{equation}
\end{theorem}

\begin{proof}
The $\infty$-category $\cM$ is presentable, and the derived tensor product
preserves colimits separately in each variable.  Hence
\eqref{an:ACGGM-general} applies to $\mathcal V=\cM$ and gives a natural
equivalence $\HSan(A)\simeq\Linf(A)$ of commutative algebras.  On the
other hand, the augmented simplicial object
$B_\bullet(\mathbb T_k,\mathbb T_k,UA)\to A$ is a colimit diagram in
$\mathrm{AAlg}_k$: after forgetting the algebra structure, it has an
extra degeneracy supplied by the unit of the monad $\mathbb T_k$, and the
forgetful functor $\mathrm{AAlg}_k\to\cM$ preserves and detects geometric
realizations \cite[Proposition~3.2.3.1]{HA}.  Being a left adjoint, the
functor $\Linf$ preserves this colimit, and it takes $\mathbb T_k(W)$ to
$\mathbb D_k(W)$.  Applying $\Linf$ to the above resolution of $A$ gives
therefore the equivalence $B^{\bL}(\D,T,A)\simeq\Linf(A)$.
\end{proof}
Theorem~\ref{an:comparison} is Proposition~\ref{main:C0} of the Introduction.  
To
relate the animated symmetric homology to the classical one, we need an
explicit model for the equivalences \eqref{an:main-equivalence} on free
algebras.  Such a model is provided by the results of
Section~\ref{a:section}.

\begin{proposition}\label{an:free-model}
For a free $k$-module $V$, the zigzag of
Corollary~\ref{a:free-homology},
\begin{equation}\label{an:free-zigzag}
 N\HS(TV)\xleftarrow{\ \cong\ }N\bF(V)\xrightarrow{\ \simeq\ }
 N\D(V)=\E(V)=\cE\circ_{\As}TV,
\end{equation}
is a zigzag of quasi-isomorphisms of $\cE$-algebras, which is natural with
respect to all algebra homomorphisms $TV\to TW$.  Consequently, Ault's
$E_\infty$-algebra $\HS(TV)$ represents $\Linf(TV)$ in
$\operatorname{CAlg}(\cM)$, naturally on the category of free algebras.
\end{proposition}

\begin{proof}
An algebra homomorphism $TV\to TW$ is determined by a $k$-linear map
$g:V\to TW$.  Under the isomorphisms of Lemma~\ref{a:free-algebra}, the
induced map $\HS(TV)\to\HS(TW)$ corresponds to the composite
\[
 \bF(V)\xrightarrow{\ \bF(g)\ }\bF(TW)\longrightarrow\bF(W),
\]
where the last arrow is the right $T$-action.  The map
$\E(V)\to\E(W)$ induced by $TV\to TW$ is the analogous composite for
$\D$.  The identity \eqref{a:right-identity} then shows that the maps
$\pi_V$ commute (strictly) with these composites.  Thus
\eqref{an:free-zigzag} is a natural zigzag of $\cE$-algebras.  Since $TV$
is a cofibrant DG algebra, $\cE\circ_{\As}TV$ represents $\Linf(TV)$.
\end{proof}

{As a consequence of Theorem~\ref{an:comparison} and
Proposition~\ref{an:free-model}, we get the following characterization of
animated symmetric homology in terms of the classical one (part $(a)$ of Theorem~\ref{main:C})}.

\begin{corollary}\label{an:sifted-extension}
{The functor
$\HSan:\mathrm{AAlg}_k\to\operatorname{CAlg}(\cM)$ is the unique $($up to
equivalence$)$ functor that preserves sifted colimits and extends Ault's
functor $F\mapsto\HS(F)$ on the category $\mathrm{FreeAss}_k$ of finitely
generated free algebras.}
\end{corollary}

\begin{proof}
{By Theorem~\ref{an:comparison}, $\HSan\simeq\Linf$;
hence $\HSan$ preserves sifted colimits (as $\Linf$ is a left adjoint).
By Proposition~\ref{an:free-model}, the restriction of $\Linf$ to
$\mathrm{FreeAss}_k$ is naturally equivalent to $F\mapsto\HS(F)$ as a
functor with values in $\operatorname{CAlg}(\cM)$.  The claim now follows
from the universal property \eqref{an:sifted-universal-property}.}
\end{proof}

\begin{remark}\label{an:independent-proof}
Since the complex $N\HS(TV)$ represents the underlying object of
$\HSan(TV)$, and since both functors $\HSan$ and $\Linf$ preserve sifted
colimits, Proposition~\ref{an:free-model} together with the universal
property \eqref{an:sifted-universal-property} provides a direct proof of
the equivalence $\HSan(A)\simeq\Linf(A)$ at the level of underlying
objects in $\cM$.  This is the argument suggested in
\cite[Remark~3.2.4]{ACGGM}.
\end{remark}

\section{Comparison with other homology theories}
\label{sec:comparisons}

In this section, we compare the animated symmetric homology with other
homology theories on associative algebras:  the classical symmetric
homology, the topological symmetric homology and the representation
homology.  The first comparison completes the proof of
Theorem~\ref{main:C}; the second is parallel to the well-known comparison
between the Hochschild, Shukla and topological Hochschild homology, which
we explain in terms of animation of Mac~Lane's classical ${\mathcal Q}$-construction.

\subsection{Comparison with classical symmetric homology}
\label{sec:classical-comparison}
The next proposition compares $\,\HSan(A)\,$ with $\,\HS(A)\,$ for an ordinary $k$-algebra $A$, equipped with Ault's $E_\infty$-algebra structure.

\begin{proposition}\label{an:classical-comparison}
For every associative unital $k$-algebra $A$, there is a natural map
\begin{equation}\label{an:ordinary-comparison}
 \kappa_A:\Linf(A)\longrightarrow\HS(A)
\end{equation}
in $\operatorname{CAlg}(\cM)$ such that the following diagram commutes:
\begin{equation}\label{an:square}
\begin{CD}
 \Linf(A) @>{\ \sim\ }>> B^{\bL}(\D,T,A)\\
 @V{\kappa_A}VV @VVV\\
 \HS(A) @>{\ \sim\ }>> B(\D,T,A)
\end{CD}
\end{equation}
Here the top arrow is the equivalence of
Theorem~\ref{an:comparison}, the bottom arrow is the equivalence of
Theorem~\ref{main:A}, and the right vertical arrow is induced by the
natural maps from derived to ordinary tensor powers of $A$.  If $A$ is
flat over $k$, both vertical arrows in {\eqref{an:square}} are equivalences.
\end{proposition}

\begin{proof}
Choose a functorial semi-free simplicial resolution
$Q_\bullet\xrightarrow{\sim}A$, so that $Q_n=TV_n$ for some free
$k$-modules $V_n$, $n\geq0$.  Since $A$
is the geometric realization of $Q_\bullet$ in $\mathrm{AAlg}_k$ and
$\Linf$ preserves colimits, $\Linf(A)$ is the geometric realization of the
simplicial object $[n]\mapsto\Linf(TV_n)$ in $\operatorname{CAlg}(\cM)$.
By Proposition~\ref{an:free-model}, this simplicial object is represented
by the bisimplicial $\DMod$-algebra $\HS(Q_\bullet)$.  Hence
\begin{equation}\label{an:Linf-model}
 \Linf(A)\,\simeq\,\operatorname{diag}\HS(Q_\bullet)
\end{equation}
in $\operatorname{CAlg}(\cM)$.  The augmentation $Q_\bullet\to A$ consists
of algebra maps; therefore, it induces a map of simplicial
$\DMod$-algebras $\operatorname{diag}\HS(Q_\bullet)\to\HS(A)$.  We define
$\kappa_A$ to be the composite of this last map with the equivalence
 {\eqref{an:Linf-model}}. {Note that the diagonal of the simplicial replacement of the diagram $\underline r\mapsto Q_\bullet^{\otimes r}$, which represents ${\bL B_{\mathrm{sym},+}}(A)$, is $\operatorname{diag}\HS(Q_\bullet)$. Hence the map $\operatorname{diag}\HS(Q_\bullet)\to\HS(A)$ represents, after normalization, the canonical map \eqref{an:underlying-comparison}}.

To see that {\eqref{an:square}} commutes, we apply the zigzag
\eqref{a:zigzag} of Proposition~\ref{a:comparison}, which is natural in
$A$, to the simplicial algebra $Q_\bullet$ and to its augmentation
$Q_\bullet\to A$.  This gives a commutative diagram of simplicial
$\DMod$-algebras
\[
\begin{CD}
 \operatorname{diag}\HS(Q_\bullet) @<{\ \sim\ }<<
 \operatorname{diag}B^{\mathrm s}(\bF,T,Q_\bullet) @>{\ \sim\ }>>
 \operatorname{diag}B^{\mathrm s}(\D,T,Q_\bullet)\\
 @VVV @VVV @VVV\\
 \HS(A) @<{\ \sim\ }<< B^{\mathrm s}(\bF,T,A) @>{\ \sim\ }>>
 B^{\mathrm s}(\D,T,A)
\end{CD}
\]
Since the underlying simplicial module of $Q_\bullet$ is a levelwise free
resolution of $A$, the diagonal of $\D(T^pQ_\bullet)$ represents
$\mathbb D_k(\mathbb T_k^p\,UA)$ for each $p\geq0$; hence the top right
corner of the diagram represents $B^{\bL}(\D,T,A)$, and the right vertical
arrow is the one described in the proposition.  Moreover, for a tensor
algebra $TV$, the augmentations
$B^{\mathrm s}(\bF,T,TV)\to\bF(V)$ and
$B^{\mathrm s}(\D,T,TV)\to\D(V)$ identify the zigzag \eqref{a:zigzag}
with the zigzag \eqref{eq:free-zigzag} of
Corollary~\ref{a:free-homology}, since $\pi$ is a map of right
$T$-modules.  Therefore, the top row of the diagram represents the top
arrow in {\eqref{an:square}}.

Finally, if $A$ is flat over $k$, then
$Q_\bullet^{\otimes r}\to A^{\otimes r}$ is a weak equivalence of
simplicial modules for each $r\geq0$.  By \eqref{a:category-bar}, the map
$\operatorname{diag}\HS(Q_\bullet)\to\HS(A)$ is then a weak equivalence,
and so is the map
$\operatorname{diag}B^{\mathrm s}(\D,T,Q_\bullet)\to
B^{\mathrm s}(\D,T,A)$, by the same argument as in
Lemma~\ref{lem:flat-bar-invariance}.
\end{proof}

\begin{proof}[Proof of Theorem~\ref{main:C}]
Part $(a)$ is Corollary~\ref{an:sifted-extension}. For part $(b)$, we define the
map $\HSan(A)\to\HS(A)$ to be the composite of the equivalence
$\HSan(A)\simeq\Linf(A)$ of Theorem~\ref{an:comparison} with the map
$\kappa_A$ of Proposition~{\ref{an:classical-comparison}}.  The diagram
\eqref{eq:square-introduction} then commutes by {\eqref{an:square}}.  If
$A$ is flat over $k$, $\kappa_A$ is an equivalence of
$E_\infty$-algebras, where $\HS(A)$ is equipped with Ault's
$E_\infty$-structure.  Hence, the induced isomorphism
$\HSan_*(A)\cong\HS_*(A)$ preserves the products and, for
$k=\mathbb F_p$, the Dyer--Lashof operations.
\end{proof}

Note that, for $k$-flat algebras, the diagram {\eqref{an:square}} together
with Theorem~\ref{an:comparison} gives another proof of
Theorem~\ref{main:B}: the equivalence $B(\D,T,A)\simeq\Linf(A)$ of
Proposition~\ref{prop:flat-derived-identification} is a chain model for
the composite of equivalences in {\eqref{an:square}}.

\begin{remark}\label{an:two-structures}
The complex
$\operatorname{diag}\HS(Q_\bullet)$ representing $\HSan(A)$ carries two 
({\it a priori}\, different) $E_\infty$-structures: one is defined by Ault's action of the
Barratt--Eccles operad, and the other comes from the construction of
\cite{ACGGM} (via Day convolution).  By Proposition~\ref{an:free-model}
and Theorem~\ref{an:comparison}, the resulting $E_\infty$-algebras are
both equivalent to $\Linf(A)$, and hence to each other.  It is natural to
expect that this last equivalence is the identity on the underlying
complex, i.e.\ Ault's $E_\infty$-structure on the symmetric bar
complex is a strict model for the $E_\infty$-structure of \cite{ACGGM}
(cf.\ \cite[Remark~2.2.6]{ACGGM}), so that the map $\HSan(A)\to\HS(A)$ of
Theorem~\ref{main:C} is, on underlying complexes, the canonical map
\eqref{an:underlying-comparison}.  However, we do not need this fact for
our results.
\end{remark}

\begin{remark}\label{an:nonflat}
For a non-flat algebra $A$, the map $\kappa_A$ is not an equivalence in
general: by Example~\ref{d:nonflat}, for $k=\Z$ and $A=\mathbb F_2$, we
have $\HSan_3(\mathbb F_2)\cong\mathbb F_2$, while
$\HS_3(\mathbb F_2)=0$. Note that the groups denoted by $H\Sigma_*(R)$ in
\cite[Section~5.2]{ACGGM}, for a discrete ring $R$, are defined in terms
of derived tensor powers over $\Z$; in our notation, these are the groups
$\HSan_*(R)$ over $k=\Z$.  By Theorem~\ref{main:C}, they coincide with the
classical symmetric homology groups of \cite{Au1} when $R$ is flat over
$\Z$, but not in general.
\end{remark}

\subsection{Comparison with topological symmetric and Hochschild homology}
\label{sec:topological-homology-comparison}

For an ordinary $k$-algebra $A$, there is a natural map of
$E_\infty$-ring spectra $\TS(HA)\to\TS(HA/Hk)$ induced by
the canonical maps from smash products to tensor products over $Hk$ (see
\cite[Remark~5.2.2]{ACGGM}).  Combining this map with
\eqref{an:spectral-relative-comparison} and
\eqref{an:ordinary-comparison}, we get 
({\it cf.} \eqref{eq:topological-introduction-comparison}):
\begin{equation}
\label{an:symmetric-comparison-maps}
 \TS(HA)\longrightarrow\TS(HA/Hk)\simeq\HSan(A)\longrightarrow \HS(A)\,.
\end{equation}
Thus, the topological symmetric homology can be related to the classical one in two steps: changing the base from the sphere spectrum to $Hk$, and replacing derived tensor powers over $k$ by ordinary ones.  The flatness over $k$ has no effect on the first map, while the second map in \eqref{an:symmetric-comparison-maps} becomes an equivalence when $A$ is $k$-flat.

The same two steps occur in the relation of the topological Hochschild
homology to the classical Hochschild homology.  For an animated $k$-algebra $B$ and a
$B$-bimodule $M$, we write $\mathrm{HH}^{\bL}_k(B;M)$ for the (derived)
Hochschild homology of $B$ over $k$ with coefficients in $M$, and set
$\mathrm{HH}^{\bL}_k(B):=\mathrm{HH}^{\bL}_k(B;B)$.  Under the equivalence
$D(k)\simeq\Mod_{Hk}$, the complex $\mathrm{HH}^{\bL}_k(B)$ corresponds to
$\mathrm{THH}(HB/Hk)$, the topological Hochschild homology of $HB$
relative to $Hk$.  If $A$ is an ordinary $k$-algebra, then  $\pi_*\mathrm{HH}^{\bL}_k(A)$ are the Shukla homology groups
$\mathrm{SH}_*(A/k)$, and there are natural maps
\begin{equation}\label{an:Hochschild-comparison-maps}
 \mathrm{THH}(HA)\longrightarrow\mathrm{THH}(HA/Hk)\simeq
 \mathrm{HH}^{\bL}_k(A)\longrightarrow\mathrm{HH}(A/k)\,,
\end{equation}
where $\mathrm{HH}(A/k)$ is the usual Hochschild complex of $A$.  On
homotopy groups, these induce the maps \eqref{eq:THH} described in the Introduction.
We will show that the first maps in \eqref{an:symmetric-comparison-maps}
and \eqref{an:Hochschild-comparison-maps} are both induced by a natural
augmentation of the \emph{animated $\mathcal Q$-construction}, which is
obtained from the classical Mac~Lane $\mathcal Q$-construction in the same way as
the animated symmetric homology is obtained from the symmetric bar
construction in Section~\ref{sec:animated}.

Recall (see, e.g., \cite[Section~13.2]{Lod98}) that  the \emph{Mac~Lane 
$(${\rm or} cubical$)$  $\mathcal Q$-construction} is a functor $ {\mathcal Q}_*: \mathrm{Ab} \to \Ch_{\ge 0}(\Z)\,$ 
assigning to an abelian group $M$ a chain complex ${\mathcal Q}_*(M)$ of free abelian
groups, whose homology is the stable homology of the Eilenberg--Mac~Lane
spaces of $M$: 
$$
H_n[\mathcal Q_*(M)]\,\cong\,\varinjlim\, H_{n+r}(K(M,r);\Z)\,. %\quad \forall\, r>n\,.
$$
%in particular, $H_0[\mathcal Q_*(M)]\cong M$.
For each $n\geq0$, the functor $\mathcal Q_n$ is a direct summand of the functor $M\mapsto\Z[M^{C_n}]$, where $C_n=\{0,1\}^n$ is the set of vertices of the $n$-cube (see \cite[Lemma~2.4]{HR21}).  If $A$
is a ring, $\mathcal Q_*(A)$ is a DG ring (with respect to the so-called Dixmier
product) augmented over $A$ (if $A$ is commutative, $\mathcal Q_*(A)$ carries, in fact, an $E_\infty$-structure, see \cite{Rich}), and the \emph{Mac~Lane homology} of $A$ is
defined by
\begin{equation}\label{an:HML}
 \mathrm{HML}_*(A):=\mathrm{HH}_*(\mathcal Q_*(A),A)\,,
\end{equation}
i.e.\ as the Hochschild homology of the DG ring $\mathcal Q_*(A)$ with coefficients
in the bimodule $A$.

Now,  using the Dold-Kan equivalence $\Gamma: \Ch_{\ge 0}(k) \xrightarrow{\sim} s\Mod_k$, we transform the cubical construction to a functor from $k$-algebras to simplicial $k$-modules:
\begin{equation}
\label{an:Q-functor}
 \mathcal Q_k:\Alg_k\,\to\,\operatorname{Fun}(\Delta^{\mathrm{op}},\Mod_k)\,,
 \qquad A\mapsto \Gamma[\,k\otimes_{\Z}\mathcal Q_*(A)\,]\,,
\end{equation}
and apply to it the same animation procedure as 
to the bar construction $B_{\rm sym}$ in Section~\ref{sec:animated}. 
First, by Lemma~\ref{an:diagram-animation} (for
$I=\Delta^{\mathrm{op}}$), the category of simplicial $k$-modules is
algebraic, its animation is the $\infty$-category
$\operatorname{Fun}(\Delta^{\mathrm{op}},\cM)$ of simplicial objects in
$\cM$, and the derived functor of
$\operatorname{colim}_{\Delta^{\mathrm{op}}}$ is the geometric
realization.  Then, by Proposition~\ref{an:animated-Q} below, the functor
$\mathcal Q_k$ preserves $1$-sifted colimits; hence
it admits an animation $\bL \mathcal Q_k := \Ani(\mathcal Q_k):\,\mathrm{AAlg}_k\to\operatorname{Fun}(\Delta^{\mathrm{op}},\cM)$, which we use ---
by analogy with \eqref{eq:HSan-composition} --- to define the
\emph{animated $\mathcal Q$-construction}
\begin{equation}\label{an:Qani-definition}
 \mathcal Q_k^{\mathrm{ani}}\,:=\,
 \bL\operatorname{colim}_{\Delta^{\mathrm{op}}}\circ\,\bL \mathcal Q_k\,:\
 \mathrm{AAlg}_k\,\to\,\cM\,.
\end{equation}
The next result is parallel to Proposition~\ref{an:animated-bar}; it
shows, in particular, that $\mathcal Q_k^{\mathrm{ani}}$ agrees with the
construction of G. Horel and M. Ramzi in \cite{HR21}.

\begin{proposition}\label{an:animated-Q}
\begin{enumerate}
\item[$(a)$] The functor $\mathcal Q_k$ preserves $1$-sifted colimits.
\item[$(b)$] For an ordinary algebra $A$, the canonical map
$\bL \mathcal Q_k(A)\to \mathcal Q_k(A)$ of \eqref{an:truncation-map} is an equivalence;
hence $\mathcal Q_k^{\mathrm{ani}}(A)$ is represented by the complex
$k\otimes_{\Z}\mathcal Q_*(A)$.
\item[$(c)$] For any $A\in\mathrm{AAlg}_k$, there is a natural equivalence
$\mathcal Q_k^{\mathrm{ani}}(A)\simeq k\otimes^{\bL}_{\Z}\bar{\mathcal Q}(A)$, where
$\bar{\mathcal Q}:D(\Z)_{\geq0}\to D(\Z)$ is the extension of the cubical construction
defined in \cite[Definition~2.13]{HR21}.  Consequently, there is an equivalence of module spectra over $Hk$:
\begin{equation}\label{an:Q-augmentation}
 H\mathcal Q_k^{\mathrm{ani}}(A)\,\simeq\,Hk\wedge HA\,.
\end{equation}
\end{enumerate}
\end{proposition}

\begin{proof}
$(a)$ The functor $\mathcal Q_k$ is given by the composition of four functors:
$$
\Alg_k\, \xrightarrow{U}\, \mathrm{Ab}\, \xrightarrow{{\mathcal Q}_*}\, 
\Ch_{\ge 0}(\Z) \,\xrightarrow{k\otimes_{\Z}\,\text{--}\,}\, \Ch_{\ge 0}(k)\, 
\xrightarrow{\Gamma}\, s\Mod_k\ ,
$$
where the first (forgetful) functor obviously preserves $1$-sifted colimits, and the last two (being left adjoints) preserve all colimits. Thus, we need only to show that  $
\mathcal Q_*:\mathrm{Ab}\to\Ch_{\geq0}(\Z)$ preserves 1-sifted colimits.
Since colimits of chain complexes are computed degreewise, it suffices to show that
$\mathcal Q_n:\mathrm{Ab}\to\mathrm{Ab}$ preserves $1$-sifted colimits for each $n \ge 0 $.  But $\mathcal Q_n$ is a direct summand of the functor $M\mapsto\Z[M^{C_n}]$, which has this
property, being the composite of a finite power of the forgetful functor
$\mathrm{Ab}\to\mathrm{Set}$ with the free abelian group functor ({\it cf.}\ the
proof of \cite[Lemma~2.16]{HR21}).

$(b)$ Let $P_\bullet\xrightarrow{\sim}A$ be a simplicial resolution of $A$
by free algebras.  Then $\bL \mathcal Q_k(A)$ is represented by the bisimplicial
$k$-module $\mathcal Q_k(P_\bullet)$, and the map in question by the augmentation
$\mathcal Q_k(P_\bullet)\to \mathcal Q_k(A)$.  Since $P_\bullet\to A$ is a weak equivalence
of simplicial sets, so is $P_\bullet^{C_n}\to A^{C_n}$; hence
$k[P_\bullet^{C_n}]\to k[A^{C_n}]$ is a weak equivalence of simplicial
$k$-modules, and so is its direct summand
$k\otimes_{\Z}\mathcal Q_n(P_\bullet)\to k\otimes_{\Z}\mathcal Q_n(A)$, for each $n\geq0$.
Since $\Gamma(C)_m\cong\bigoplus_{[m]\twoheadrightarrow[n]}C_n$ for any
chain complex $C$, it follows that $\mathcal Q_k(P_\bullet)_m\to \mathcal Q_k(A)_m$ is a
weak equivalence for each $m\geq0$.  This proves the first claim; the
second follows, since the geometric realization of a simplicial
$k$-module $X$ (viewed as a simplicial object in $\cM$) is represented by
its normalization $NX$.

$(c)$ Both functors, $\mathcal Q_k^{\mathrm{ani}}$ and
$A\mapsto k\otimes^{\bL}_{\Z}\bar{\mathcal Q}(A)$, preserve sifted colimits.  On a
finitely generated free algebra $F$, both are represented by the complex
$k\otimes_{\Z}\mathcal Q_*(F)$, naturally in $F$: the first by part $(b)$, and the
second because $\bar{\mathcal Q}$ agrees with $\mathcal Q_*$ on abelian groups
\cite[Proposition~2.14]{HR21} and $\mathcal Q_*(F)$ is a complex of free abelian
groups.  Hence, by \eqref{an:sifted-universal-property}, the two functors
are equivalent.  The last claim follows from the main theorem of
\cite{HR21}, which gives a natural equivalence
$H\bar{\mathcal Q}(M)\simeq H\Z\wedge HM$ for all $M\in D(\Z)_{\geq0}$ (see
\cite[Theorem~5.1]{HR21}).
\end{proof}

The functor $\mathcal Q_k^{\mathrm{ani}}$ has a natural multiplicative structure.
Indeed, for an ordinary $k$-algebra $A$, the complex
$k\otimes_{\Z}\mathcal Q_*(A)$ is a DG $k$-algebra augmented over $A$.
Restricting the functor $A\mapsto k\otimes_{\Z}\mathcal Q_*(A)$ to finitely
generated free algebras and applying
\eqref{an:sifted-universal-property} with $\mathcal V=\mathrm{AAlg}_k$,
we get a functor $\mathrm{AAlg}_k\to\mathrm{AAlg}_k$ that preserves
sifted colimits and, by Proposition~\ref{an:animated-Q}$(b)$, lifts
$\mathcal Q_k^{\mathrm{ani}}$.  Thus, for every $A\in\mathrm{AAlg}_k$,
$\mathcal Q_k^{\mathrm{ani}}(A)$ is an animated $k$-algebra equipped with a
natural augmentation $\epsilon_A:\mathcal Q_k^{\mathrm{ani}}(A)\to A$.  Since the
equivalence of \cite[Theorem~5.1]{HR21} is compatible with (lax) monoidal
structures, \eqref{an:Q-augmentation} is an equivalence of $E_1$-algebras
over $Hk$, under which $\epsilon_A$ corresponds to the action map
$Hk\wedge HA\to HA$.  If $A$ is an ordinary $k$-algebra,
$\mathcal Q_k^{\mathrm{ani}}(A)$ is represented by the DG algebra
$k\otimes_{\Z}\mathcal Q_*(A)$, and $\epsilon_A$ by its augmentation (thus, in
contrast to the symmetric bar construction, animation does not change the
$\mathcal Q$-construction on ordinary algebras, whether flat or not); in general,
$\mathcal Q_k^{\mathrm{ani}}(A)$ is represented by the total complex of
$k\otimes_{\Z}\mathcal Q_*(P_\bullet)$, where $P_\bullet$ is a simplicial free
algebra representing $A$ (cf.\ \cite[Definition~3.2]{HR21}).

\begin{proposition}
\label{an:maclane-comparison}
Let $A$ be an animated associative $k$-algebra, and let
$\mathcal Q:= \mathcal Q_k^{\mathrm{ani}}(A)$.
\begin{enumerate}
\item[$(a)$] There are natural equivalences of spectra
\begin{equation}
\label{an:Q-topological-models}
 \mathrm{THH}(HA)\,\simeq\,\mathrm{HH}^{\bL}_k(\mathcal Q;A)\,,
 \qquad
 \TS(HA)\,\simeq\,A\otimes_{\mathcal Q}^{\bL}\HSan(\mathcal Q)\,,
\end{equation}
where $A$ is regarded as a $\mathcal Q$-bimodule via the augmentation
$\epsilon_A$, and $\HSan(\mathcal Q)$ as a left $\mathcal Q$-module via
the canonical map
$\mathcal Q\to\Linf(\mathcal Q)\simeq\HSan(\mathcal Q)$.
\item[$(b)$] Under the equivalences \eqref{an:Q-topological-models}, the
change-of-base maps
\begin{equation}\label{an:Q-comparison-maps}
 \mathrm{THH}(HA)\longrightarrow\mathrm{HH}^{\bL}_k(A)\,,
 \qquad
 \TS(HA)\longrightarrow\HSan(A)
\end{equation}
correspond to the maps induced by $\epsilon_A$.
\end{enumerate}
\end{proposition}

\begin{proof}
Let $K:=Hk$ and $R:=HA$.  By \eqref{an:Q-augmentation}, the algebra
$\mathcal Q$ corresponds to the $K$-algebra $K\wedge R$, and the
augmentation $\epsilon_A$ to the action map $K\wedge R\to R$.
All smash and tensor products of spectra below are understood in the
derived sense.

For the Hochschild homology, recall that
$\mathrm{HH}^{\bL}_k(\mathcal Q;A)$ is the geometric realization of the
cyclic bar construction, which is given in simplicial degree $n$ by
\[
 R\otimes_K(K\wedge R)^{\otimes_Kn}\,\simeq\,R\wedge R^{\wedge n}\,.
\]
These equivalences are compatible with faces and degeneracies; hence,
passing to geometric realizations, we get the first equivalence in
\eqref{an:Q-topological-models} (cf.\ the base change formula for
Hochschild homology in \cite[Proposition~1.9 and Theorem~1.11]{HR21}).
The map
$\mathrm{HH}^{\bL}_k(\mathcal Q;A)\to\mathrm{HH}^{\bL}_k(A)$ induced by
$\epsilon_A$ is given in simplicial degree $n$ by the natural map
$R\wedge R^{\wedge n}\to R\otimes_KR^{\otimes_Kn}$ from the smash product
over the sphere spectrum to the one over $K$; hence it coincides with the
first map in \eqref{an:Q-comparison-maps}.

For the symmetric homology, note that the extension of scalars
$K\wedge(\,\text{--}\,)$ is a symmetric monoidal functor that preserves
colimits; hence
\begin{equation}\label{an:Q-symmetric-base-change}
 \HSan(\mathcal Q)\,\simeq\,\TS(K\wedge R/K)\,\simeq\,K\wedge X\,,
 \qquad X:=\TS(R)\,.
\end{equation}
We regard $X$ as a left $R$-module via the canonical map $R\to X$, and
$K\wedge R$ as a right $R$-module via the map $\eta:R\to K\wedge R$
induced by the unit of $K$.  Then the equivalence
\eqref{an:Q-symmetric-base-change} identifies $\HSan(\mathcal Q)$ with
$(K\wedge R)\otimes_RX$ as a left module over $K\wedge R$.  Since
$\epsilon_A\circ\eta=\mathrm{id}_R$, we have
\[
 R\otimes_{K\wedge R}\HSan(\mathcal Q)\,\simeq\,
 R\otimes_{K\wedge R}(K\wedge R)\otimes_RX\,\simeq\,
 R\otimes_RX\,\simeq\,X\,,
\]
which gives the second equivalence in \eqref{an:Q-topological-models}.
Now, under \eqref{an:Q-symmetric-base-change}, the map
$\HSan(\epsilon_A):\HSan(\mathcal Q)\to\HSan(A)$ corresponds to the
$K$-linear extension $K\wedge X\to\TS(R/K)$ of the change-of-base map
$\beta:X\to\TS(R/K)\simeq\HSan(A)$.  Hence the map
\[
 X\,\simeq\,R\otimes_{K\wedge R}\HSan(\mathcal Q)
 \longrightarrow R\otimes_R\HSan(A)\,\simeq\,\HSan(A)
\]
induced by $\epsilon_A$ coincides with $\beta$, which is the second map in
\eqref{an:Q-comparison-maps}.
\end{proof}

For an ordinary $k$-algebra $A$, the complex
$\mathrm{HH}^{\bL}_k(\mathcal Q;A)$ is represented by the Hochschild
complex of the DG algebra $k\otimes_{\Z}\mathcal Q_*(A)$ over $k$ with coefficients
in $A$, which is isomorphic to that of the DG ring $\mathcal Q_*(A)$; hence, by
\eqref{an:HML}, its homotopy groups are $\mathrm{HML}_*(A)$.  Thus, in this
case, the first equivalence in \eqref{an:Q-topological-models} is the
theorem of Pirashvili and Waldhausen \cite{PW} (in the form given in
\cite[Theorem~7.1]{HR21}), and the first map in
\eqref{an:Q-comparison-maps} induces the natural map
$\mathrm{HML}_*(A)\to\mathrm{SH}_*(A/k)$ from the Mac~Lane homology to the
Shukla homology of $A$ (cf.~\cite[Section~9]{BP}).  Composing the maps
\eqref{an:Q-comparison-maps} with the natural maps to
$\mathrm{HH}(A/k)$ and $\HS(A)$, we recover
\eqref{an:Hochschild-comparison-maps} and
\eqref{an:symmetric-comparison-maps}, respectively.

\begin{remark}\label{an:spectral-comparison}
Note that the second equivalence in \eqref{an:Q-topological-models} is an
equivalence of spectra (in fact, of left $HA$-modules) but not of ring
spectra: by \eqref{an:Q-symmetric-base-change}, the animated symmetric
homology of the algebra $\mathcal Q$ itself is $Hk\wedge\TS(HA)$.

\end{remark}

\subsection{Comparison with representation homology}
\label{sec:representation}

Recall that the one-dimensional representation homology is the homology
of derived abelianization of simplicial algebras \cite{BKR,BR23}.  Let
$s\Alg_k$ and $s\mathrm{Comm}_k$ denote the categories of simplicial
associative and simplicial commutative $k$-algebras, respectively.  The
adjunction
\[
 (\,\text{--}\,)_{\mathrm{ab}}:s\Alg_k
 \rightleftarrows s\mathrm{Comm}_k:\mathrm{incl}
\]
is a Quillen adjunction for the standard model structures.  For
$A\in s\Alg_k$, we set
\[
 \bL(A)_{\mathrm{ab}}:=Q_{\mathrm{ab}},
 \qquad
 \HR_*(A,k):=\pi_*[\bL(A)_{\mathrm{ab}}],
\]
where $Q\xrightarrow{\sim}A$ is a cofibrant simplicial resolution of $A$.
In terms of $\infty$-categories, the functor
$\bL(\,\text{--}\,)_{\mathrm{ab}}$ is the left adjoint of the forgetful
functor $\mathrm{ACAlg}_k\to\mathrm{AAlg}_k$, where
\[
 \mathrm{ACAlg}_k:={\Ani(\mathrm{CAlg}_k)=\operatorname{Fun}_{\Pi}(\mathrm{Poly}_k^{\mathrm{op}},\mathcal{S})}
 \simeq s\mathrm{Comm}_k[W^{-1}]
\]
is the $\infty$-category of animated commutative $k$-algebras {(see {\cite[Definition~4.1.1, Remark 4.1.2]{DAGV}}).  Equivalently, $\bL(\,\text{--}\,)_{\mathrm{ab}}$ is the derived functor, in the sense of \eqref{an:LF-notation}, of the abelianization functor $\Alg_k\to\mathrm{CAlg}_k$.}  Now, the normalization functor takes simplicial
commutative algebras to commutative DG algebras, which are
$\cE$-algebras via the augmentation $\cE\to\Com$.  This defines a functor
\[
 \nu:\mathrm{ACAlg}_k\longrightarrow\operatorname{CAlg}(\cM)
\]
that preserves sifted colimits and commutes with the forgetful functors to
$\mathrm{AAlg}_k$.  The functor $\nu$ is \emph{not} an equivalence over a
general ring $k$ (see {\cite[Warning~7.1.4.21]{HA}}).  For
$A\in\mathrm{AAlg}_k$, the unit map $A\to\bL(A)_{\mathrm{ab}}$ of the
abelianization adjunction is a map of $E_1$-algebras in $\cM$, which, by
the universal property of $\Linf$, extends uniquely to a natural map
\begin{equation}\label{an:representation-comparison}
 \chi_A:\Linf(A)\longrightarrow\nu[\bL(A)_{\mathrm{ab}}]
\end{equation}
in $\operatorname{CAlg}(\cM)$.  This is the map
\eqref{eq:comparison-introduction} of the Introduction.

\begin{proposition}\label{prop:comparison-to-representation}
$(a)$ Let $A$ be an ordinary $k$-algebra that is flat over $k$.  Then,
under the isomorphism $\HS_*(A)\cong H_*[\Linf(A)]$ induced by the map
{\eqref{an:ordinary-comparison}}, the map $\chi_A$ induces on homology the
natural map
\[
 \mathtt{SR}(A)_*:\HS_*(A)\longrightarrow\HR_*(A,k)
\]
constructed in \cite[Proposition~3.1 and Remark~3.1]{BR23}.

$(b)$ The map $\chi_A$ is an equivalence for all $A\in\mathrm{AAlg}_k$ if
and only if $k$ is a $\Q$-algebra.
\end{proposition}

\begin{proof}
Both functors in {\eqref{an:representation-comparison}} preserve sifted
colimits.  Hence, by \eqref{an:sifted-universal-property}, the natural
transformation $\chi$ is determined by its restriction to free algebras.
For $A=TV$, we have $\Linf(TV)=\E(V)$ and
$\bL(TV)_{\mathrm{ab}}=\Sym(V)$, and $\chi_{TV}$ is the unique map of
$\cE$-algebras extending the inclusion $V\hookrightarrow\Sym(V)$, i.e.\ the
map
\begin{equation}\label{an:epsilon}
 \varepsilon_V:\E(V)\longrightarrow\Sym(V)
\end{equation}
induced by the augmentation $\cE\to\Com$.

$(a)$ Let $Q_\bullet\xrightarrow{\sim}A$ be a semi-free simplicial
resolution of $A$ as in the proof of
Proposition~{\ref{an:classical-comparison}}, with $Q_n=TV_n$, so that
$\bL(A)_{\mathrm{ab}}=(Q_\bullet)_{\mathrm{ab}}$.  Applying the operad augmentation $\DMod \to {\rm Com}$ in each resolution degree yields a map of (bi)simplicial $\DMod$-algebras $\DMod \circ_{\rm As} Q_\bullet \to {\rm Com} \circ_{\rm As} Q_\bullet$.  Its diagonal represents $\chi_A$ after identifying the (diagonal of the) target canonically with $(Q_\bullet)_{\mathrm{ab}}$. Under the equivalence {\eqref{an:Linf-model}}, this corresponds to the
map $\operatorname{diag}\HS(Q_\bullet)\to(Q_\bullet)_{\mathrm{ab}}$
whose component in resolution degree $n$ is given by the composite
\[
 \HS(TV_n)\xleftarrow{\ \cong\ }\bF(V_n)
 \xrightarrow{\ \pi\ }\D(V_n)
 \xrightarrow{\ \varepsilon\ }\Sym(V_n).
\]
This composite is induced by the augmentations
$k[\Nv(\underline r\backslash\dS_+)]\to k$; hence, in terms of the coend
formula \eqref{a:coend}, it is the canonical map
\[
 \HS(Q_n)\longrightarrow k\otimes_{\dS_+}B_{\mathrm{sym},+}Q_n
 \cong(Q_n)_{\mathrm{ab}},
\]
where the last isomorphism is \cite[Theorem~86]{Au1}.  But this is
precisely the map that induces $\mathtt{SR}(A)_*$ on homology (see the
proof of Proposition~3.1 in \cite{BR23}), while
$H_*[\operatorname{diag}\HS(Q_\bullet)]\cong\HS_*(A)$ by
Proposition~{\ref{an:classical-comparison}}.

$(b)$ If $k$ is a $\Q$-algebra, then $H_i(\Sigma_r,M)=0$ for all $i>0$
and all $k[\Sigma_r]$-modules $M$; hence
$\cE(r)\otimes_{k[\Sigma_r]}V^{\otimes r}\to(V^{\otimes r})_{\Sigma_r}$
is a quasi-isomorphism for every $k$-module $V$ and every $r\geq0$.  Thus
{\eqref{an:epsilon}} is a quasi-isomorphism for every $V$, and $\chi$,
being an equivalence on free algebras, is an equivalence on all of
$\mathrm{AAlg}_k$.  Conversely, suppose that a prime $p$ is not invertible
in $k$.  For $A=k[t]=T(k)$, the map $\chi_A$ is the augmentation
$\varepsilon_k:\E(k)\to k[t]$, where
    $H_*[\E(k)]\cong\bigoplus_{r\geq0}H_*(\Sigma_r,k)$ by
Corollary~\ref{a:one-variable}.  Note that $H_{2p-3}(C_p,k) \cong k/pk$. Let $ i: C_p \hookrightarrow \Sigma_p$ be the inclusion and ${\rm tr}:H_{2p-3}(\Sigma_p,k) \to H_{2p-3}(C_p,k)$ be the transfer map. In the double coset formula for ${\rm tr} \circ i_\ast$, intersections outside the normalizer are trivial and do not contribute in positive homological degree. The remaining summands are indexed by $N_{\Sigma_p}(C_p)/C_p \cong \mathbb{F}_p^{\times}$. An automorphism $a$ of $C_p$ acts on $H_{2p-3}(C_p,k)$ by $a^{p-1}={\rm Id}$. Hence, ${\rm tr} \circ i_\ast=(p-1){\rm Id}$. This is invertible on $k/pk$, hence $i_\ast$ is split injective. It follows that
$H_{2p-3}(\Sigma_p,k)$ contains $k/pk\ne0$.  Hence $\chi_{k[t]}$ is not
an equivalence.
\end{proof}

As an immediate consequence of
Proposition~{\ref{prop:comparison-to-representation}}, we get the following
generalization of the main theorem of \cite{BR23}.

\begin{corollary}\label{cor:Q-algebras}
Let $k$ be a commutative $\Q$-algebra.  Then, for any associative
$k$-algebra $A$ that is flat over $k$, the map $\mathtt{SR}(A)_*$ is an
isomorphism of graded commutative algebras
\[
 \HS_*(A)\cong\HR_*(A,k).
\]
Conversely, if $k$ is not a $\Q$-algebra, then $\mathtt{SR}(A)_*$ is not
an isomorphism for $A=k[t]$.
\end{corollary}

Proposition~\ref{prop:comparison-to-representation}$(b)$ and Corollary~\ref{cor:Q-algebras} prove Theorem~\ref{main:D} of the Introduction.
When $k$ is a field of characteristic zero, Corollary~{\ref{cor:Q-algebras}}
is \cite[Theorem~1.1]{BR23}.  Note that the difference between symmetric
homology and representation homology over a general ring is the difference
between two notions of a `derived commutative algebra': the free
$E_\infty$-algebra $\Linf(T(k))\simeq\mathbb D_k(k)$ on one generator has
homology $\bigoplus_{r\geq0}H_*(\Sigma_r,k)$, while the free animated
commutative algebra on one generator is the polynomial ring $k[t]$.  {Note also that, unlike $\bL(\,\text{--}\,)_{\mathrm{ab}}$, the functor $\Linf$ is not the derived functor of a functor between algebraic categories in the sense of \eqref{an:LF-notation}: such derived functors take free algebras to discrete objects, while $\Linf(T(k))$ is not discrete unless $k$ is a $\Q$-algebra.}

\begin{remark}\label{an:animation-and-HR}
{We can now justify the interpretation of the map $\chi_A$ in terms of
animation given in the Introduction.  The composition of the functors
$\Bsym:\Alg_k\to\operatorname{Fun}(\dS,\Mod_k)$ and
$\operatorname{colim}_{\dS}:\operatorname{Fun}(\dS,\Mod_k)\to\Mod_k$ is
the abelianization functor $A\mapsto\HS_0(A)\cong A_{\mathrm{ab}}$ (see
\cite[Theorem~86]{Au1}), regarded as a functor $\Alg_k\to\Mod_k$.  Since
this functor factors through $\mathrm{CAlg}_k$ and takes free algebras to
polynomial algebras, its derived functor is the underlying module of
$\bL(A)_{\mathrm{ab}}$, by \cite[Proposition~5.1.5$(b)$]{CS24}.  This gives
the last isomorphism in \eqref{eq:three-theories}; the first two follow
from Lemma~\ref{an:diagram-animation}$(c)$ and
Proposition~\ref{an:animated-bar}$(c)$, respectively.  Moreover, on
underlying objects in $\cM$, the map $\chi_A$ of
{\eqref{an:representation-comparison}} is the natural transformation
\eqref{an:composition} for $F=\Bsym$ and $G=\operatorname{colim}_{\dS}$:
indeed, both are natural transformations between functors that preserve
sifted colimits, and on a free algebra $TV$, both are given by the
truncation map $\E(V)\to H_0[\E(V)]=\Sym(V)$.  Finally, by the proof of
Proposition~{\ref{prop:comparison-to-representation}}$(b)$, if $k$ is a
$\Q$-algebra, the complex
$\bL\operatorname{colim}_{\dS}(\Bsym F)\simeq\E(V)$ is discrete for every
free algebra $F=TV$; thus, in this case, the second condition of
\cite[Proposition~5.1.5$(b)$]{CS24} holds.}
\end{remark}

\begin{remark}\label{an:groups}
For group algebras, a topological analogue of the map
{\eqref{an:representation-comparison}} was studied in \cite{BR24}.
Specifically, it is shown in \cite{BR24} that, for any (homotopy
simplicial) group $\Gamma$ and any commutative ring $k$, the
one-dimensional representation homology of $\Gamma$ is given by
$\HR_*(\Gamma,k^\times)\cong
H_*(\Omega\,\mathrm{SP}^\infty(B\Gamma);k)$, where $\mathrm{SP}^\infty$
denotes the infinite symmetric product, and there is a natural map
$\HS_*(k[\Gamma])\to\HR_*(\Gamma,k^\times)$ induced by the canonical map
of spaces
\[
 \Omega\,\Omega^\infty\Sigma^\infty(B\Gamma)\longrightarrow
 \Omega\,\mathrm{SP}^\infty(B\Gamma)
\]
that relates the stable homotopy of $B\Gamma$ to its singular homology
(see \cite[Theorems~1.1 and~1.2]{BR24}).  This last map is a rational
homotopy equivalence but need not be   an integral one
({\it cf.}~Proposition~{\ref{prop:comparison-to-representation}}$(b)$).
\end{remark}

\subsection*{AI Disclosure} This work began as an exploration, carried out with the help of Claude (Anthropic), of possible extensions of our earlier
work \cite{BR23}. We acknowledge Claude for helping us to draft and check a few technical arguments and examples (in particular, Example~\ref{d:nonflat} in Section~\ref{sec:derived-comparison}). We take full responsibility for all results in this paper.
\subsection*{Acknowledgements}
We would like to thank Gabriel Angelini-Knoll for his interesting comments, 
and in particular, for clarifying to us the connection of Proposition~\ref{main:C0}  with general results of \cite{ACGGM}.


\begin{thebibliography}{1}
\bibitem%[AKMP]
{AKMP}
G. Angelini-Knoll, M. Merling, and M. P\'eroux,
\emph{Topological $\Delta G$-homology of rings with twisted $G$-action},
Adv. Math. \textbf{493} (2026), article~110907.

\bibitem%[AKCGMP]
{ACGGM}
G. Angelini-Knoll, D. Chan, T. Gerhardt, M. Merling, and M. P\'eroux,
\emph{Topological symmetric and braid homologies},
preprint, \href{https://arxiv.org/abs/2605.22946v2}{arXiv:2605.22946v2},
November~6, 2026.

\bibitem%[Au1]
{Au1}
S. V. Ault, \emph{Symmetric homology of algebras},
Algebr. Geom. Topol. \textbf{10} (2010), 2343--2408.

\bibitem%[Au2]
{Au2}
S. V. Ault, \emph{Homology operations in symmetric homology},
Homology Homotopy Appl. \textbf{16} (2014), no.~2, 239--261.

\bibitem%[AF07]
{AF07}
S. Ault and Z. Fiedorowicz, \emph{Symmetric homology of algebras},
preprint, \href{https://arxiv.org/abs/0708.1575}{arXiv:0708.1575}, 2007.

\bibitem%[BE]
{BE}
M. G. Barratt and P. J. Eccles, \emph{$\Gamma^+$-structures. I.
A free group functor for stable homotopy theory},
Topology \textbf{13} (1974), 25--45.

\bibitem%[BP]
{BP}
H.-J. Baues and T. Pirashvili, 
\emph{Comparison of Mac Lane, Shukla and Hochschild cohomologies},
J. Reine Angew. Math. \textbf{598} (2006), 25--69. 

\bibitem%[BKR]
{BKR}
Y. Berest, G. Khachatryan, and A. Ramadoss,
\emph{Derived representation schemes and cyclic homology},
Adv. Math. \textbf{245} (2013), 625--689.

\bibitem%[BR23]
{BR23}
Y. Berest and A. C. Ramadoss,
\emph{Symmetric homology and representation homology},
Trans. Amer. Math. Soc. \textbf{376} (2023), no.~9, 6475--6496.

\bibitem%[BR24]
{BR24}
Y. Berest and A. C. Ramadoss,
\emph{Derived character maps of group representations},
Algebr. Geom. Topol. \textbf{24} (2024), no.~9, 4991--5044.

\bibitem%[BF]
{BF}
C. Berger and B. Fresse, \emph{Combinatorial operad actions on cochains},
Math. Proc. Cambridge Philos. Soc. \textbf{137} (2004), 135--174.

\bibitem%[BM]
{BM}
C. Berger and I. Moerdijk, \emph{Axiomatic homotopy theory for operads},
Comment. Math. Helv. \textbf{78} (2003), 805--831.

\bibitem%[BCL]
{BCL}
C. Braun, J. Chuang and A. Lazarev, \emph{Derived localization of algebras and modules}, Adv. Math. \textbf{328} (2018), 555--622.

\bibitem%[CS24]
{CS24}
K. \v{C}esnavi\v{c}ius and P. Scholze,
\emph{Purity for flat cohomology},
Ann. of Math. (2) \textbf{199} (2024), no.~1, 51--180.

\bibitem%[Co]
{Co}
A. Connes, \textit{Cohomologie cyclique et foncteurs Ext},
C. R. Acad. Sci. Paris S\'er. I Math. \textbf{296} 
(1983), no. 23, 953--958.

\bibitem%[F]
{F}
Z. Fiedorowicz, \emph{The symmetric bar construction}, unpublished
preprint, 1991.

\bibitem%[FL]
{FL}
Z. Fiedorowicz and J.-L. Loday,
\emph{Crossed simplicial groups and their associated homology},
Trans. Amer. Math. Soc. \textbf{326} (1991), no.~1, 57--87.

\bibitem%[Fr]
{Fr}
B. Fresse, \emph{Modules over operads and functors},
Lecture Notes in Mathematics, vol.~1967, Springer, Berlin, 2009.

\bibitem%[Hin]
{Hin}
V. Hinich, \emph{Rectification of algebras and modules},
Doc. Math. \textbf{20} (2015), 879--926.


\bibitem%[HR21]
{HR21}
G. Horel and M. Ramzi,
\emph{A multiplicative comparison of Mac~Lane homology and topological
Hochschild homology},
Ann. K-Theory \textbf{6} (2021), no.~3, 571--605.

\bibitem%[Kh]
{Khan}
A. A. Khan, \emph{Lectures on algebraic stacks},
lecture notes,
\href{https://arxiv.org/abs/2310.12456v3}{arXiv:2310.12456v3},
version of April~9, 2026.

\bibitem%[Lod98]
{Lod98}
J.-L. Loday, \emph{Cyclic homology}, second edition,
Grundlehren der mathematischen Wissenschaften, vol.~301,
Springer-Verlag, Berlin, 1998.

\bibitem%[LV]
{LV}
J.-L. Loday and B. Vallette, \emph{Algebraic operads},
Grundlehren der mathematischen Wissenschaften, vol.~346,
Springer, Heidelberg, 2012.

\bibitem%[DAGV]
{DAGV}
J. Lurie, \emph{Derived Algebraic Geometry V: Structured Spaces}, preprint (2011), \href{https://arxiv.org/abs/0905.0459}{arXiv:0905.0459}.

\bibitem%[HA]
{HA}
J. Lurie, \emph{Higher algebra},
version of September~18, 2017,
\url{https://www.math.ias.edu/~lurie/papers/HA.pdf}.

\bibitem%[HTT]
{HTT} 
J. Lurie, \emph{Higher topos theory},
Annals of Mathematics Studies, vol.~170,
Princeton University Press, Princeton, NJ, 2009.

\bibitem%[SAG]
{SAG}
J. Lurie, \emph{Spectral Algebraic Geometry}, version of February 3, 2018, \url{https://www.math.ias.edu/~lurie/papers/SAG-rootfile.pdf}.

\bibitem%[May]
{May}
J. P. May, \emph{The geometry of iterated loop spaces},
Lecture Notes in Mathematics, vol.~271,
Springer-Verlag, Berlin--New York, 1972.

\bibitem%[May74]
{May74}
J. P. May, \emph{$E_\infty$ spaces, group completions, and permutative
categories}, in: New developments in topology (Proc. Sympos. Algebraic
Topology, Oxford, 1972), London Math. Soc. Lecture Note Ser., vol.~11,
Cambridge Univ. Press, London, 1974, pp.~61--93.

\bibitem%[PW]
{PW}
T. Pirashvili and F. Waldhausen,
\emph{Mac Lane homology and topological Hochschild homology},
J. Pure Appl. Algebra \textbf{82} (1992), no.~1, 81--98.

\bibitem%{Pst}
{Pst}
P. Pstrągowski, \emph{Synthetic spectra and the cellular motivic category}, Invent. Math. \textbf{232} (2023), 553--681.

\bibitem%
{Rich}
B. Richter, \emph{$E_{\infty}$-structure for 
${\mathcal Q}_*(R)$}, Math. Ann. \textbf{316} (2000), no.~3, 547--564.

\bibitem%[Sh]
{Sh}
U. Shukla, \emph{Cohomologie des alg\`ebres associatives},
Ann. Sci. \'Ecole Norm. Sup. (3) \textbf{78} (1961), 163--209.
\end{thebibliography}
\end{document}